\documentclass[reqno]{amsart}
\usepackage[utf8]{inputenc}
\usepackage{amsmath}
\usepackage{amsfonts}
\usepackage{mathrsfs}
\usepackage{amssymb}
\usepackage{amsthm}
\usepackage{enumerate}
\usepackage{appendix}
\usepackage{xcolor}
\usepackage{comment}
\usepackage{hyperref}
\usepackage{geometry}
\usepackage{microtype}
\usepackage{fullpage}
\usepackage{mathtools}
\usepackage{dsfont}
\usepackage[nameinlink,noabbrev]{cleveref}
\newtheorem{thm}{Theorem}[section]
\newtheorem{cor}[thm]{Corollary}
\newtheorem{lem}[thm]{Lemma}
\newtheorem{prop}[thm]{Proposition}

\theoremstyle{definition}
\newtheorem{assu}[thm]{Assumption}
\newtheorem{defn}[thm]{Definition}
\numberwithin{equation}{section}
\def\bR{\mathbb{R}}

\def\bZ{\mathbb{Z}}

\def\bC{\mathbb{C}}

\theoremstyle{remark}
\newtheorem{rem}[thm]{Remark}

\crefname{thm}{Theorem}{Theorems}
\crefname{cor}{Corollary}{Corollaries}
\crefname{lem}{Lemma}{Lemmas}
\crefname{prop}{Proposition}{Propositions}
\crefname{assu}{Assumption}{Assumptions}
\crefname{defn}{Definition}{Definitions}
\crefname{rem}{Remark}{Remarks}
\title{Resonance, Energy Transfer and Radiation Damping for Cubic Klein-Gordon Equations in 2D}

\author{Kai Fan}
\address{School of Mathematical Sciences, Fudan University, Shanghai 200433, P. R. China.}
\email{kfan24@m.fudan.edu.cn}

\date{\today}

\begin{document}

\begin{abstract}
		In this paper, we study the two dimensional cubic Klein–Gordon equations with a potential $V$.
		 We assume that the linear operator $B=\sqrt{-\Delta+V+m^2}$ has a unique positive eigenvalue $\omega$ satisfying
		 either $\frac{m}{3}<\omega<m$ or $\frac{m}{5}<\omega<\frac{m}{3}$. We establish the precise decay rate of the discrete 
		 mode due to energy transfer to the continuous spectrum, thereby extending the classical results of Soffer 
		 and Weinstein (1999) to two dimensions. Our approach is based on 
		 a refined Birkhoff normal form developed by Lei, Liu, Yang in \cite{lly1}, together with dispersive and weighted estimates.
\end{abstract}

\maketitle

\tableofcontents
\section{Introduction}
\subsection{Setting of the problem}
We consider the following cubic Klein-Gordon equation with a potential in $1+2$ dimensions:
\begin{equation}\label{NLKG}
		\begin{cases}
			\partial^2_t u-\Delta u + m^2u + V(x) u = u^3, & t>0, x\in \bR^2, \\
			u(0,x) = u_0(x), \quad \partial_t u(0,x) = u_1(x).
		\end{cases} 
\end{equation}
	The potential $V$ is a smooth, real-valued potential that decays sufficiently fast. 
	The precise assumptions on $V$ will be stated later. 
	In our setting, the spectrum of the linear operator $H=-\Delta+V+m^2$ consists of purely absolutely
	 continuous spectrum $[m^2,\infty)$ and a unique positive simple eigenvalue, $\omega^2<m^2$ with the associated normalized eigenfunction $\varphi(x)$:
		$$H\varphi =\omega^2\varphi.$$
	Consequently, the associated linear equation
	\begin{align*}
		\partial^2_t u-\Delta u + m^2u + V(x) u =0
	\end{align*}
   admits a two-parameter family of spatially localized, time-periodic solutions
	\begin{align*}
		u_{A,\theta}(t,x)=A\cos(\omega t +\theta)\varphi(x),\quad A,\theta \in \bR.
	\end{align*}
	These solutions are known as bound states. A natural question is whether these time-periodic, spatially localized solutions persist and, more generally what is the long time dynamics
	 of these bound states under nonlinear Hamiltonian perturbations. In this paper, we address this question for the cubic Klein–Gordon equation in two spatial dimensions.

	\subsection{Main results}
We first state the precise assumptions on potential $V$ .
\begin{assu}\label{ass}
	(V1) $V$ is real-valued, smooth and decays sufficiently fast.
	\\(V2) $V$ is generic, i.e., 0 is neither an eigenvalue nor a resonance of the operator $-\Delta+V$.
	\\(V3) The spectrum of the operator
		$H = -\Delta + V + m^2 \triangleq B^2$ consists of purely absolutely continuous spectrum $[m^2, +\infty)$, and a unique positive
		simple eigenvalue, $\omega^2<m^2$ with the associated normalized eigenfunction $\varphi(x)$:
		$$B^2\varphi =\omega^2\varphi.$$
	\\(V4) The Fermi Golden Rule condition holds:
	\begin{align*}
		\gamma>0
	\end{align*}
	where $\gamma$ is defined in \eqref{gamma}.
\end{assu}
	
Let $\mathbf{P}_c$ denote the projection onto the continuous spectral subspace of $B$ and set $\mathbf{P}_d=I-\mathbf{P}_c$. We define the norm $\|\cdot\|_X$ as
\begin{align*}
	\|u\|_X=\|u\|_{W^{2,1}}+\|u\|_{W^{2,2}}.
\end{align*}

Our main result is the following.
\begin{thm}\label{thm}
	Let $(2N-1)\omega<m<(2N+1)\omega$ for some $N\in\{1,2\}$ and $C_0$ be a positive constant. Under \cref{ass}, there exists a small constant $\varepsilon_0>0$ such that, 
	for any $0<\varepsilon\leq\varepsilon_0$, if the initial data $u_0,u_1$ satisfy
	\begin{align}
		&|(u_0,\varphi)|+|(u_1,\varphi)|=\varepsilon\label{cond1}
		\\ &\|u_0\|_X+\|u_1\|_X\leq C_0\varepsilon\label{cond2}
	\end{align}
	Then equation \eqref{NLKG} admits a unique global solution $u(t,x)$ such that the following  hold:
	\begin{align}\label{dec1}
		\|\mathbf{P}_du\|_{L^{\infty}}+\|\mathbf{P}_d\partial_tu\|_{L^{\infty}}\approx \frac{\varepsilon}{(1+\varepsilon^{4N}t)^{\frac{1}{4N}}},
	\end{align}
	and
	\begin{align}\label{dec2}
		\|\mathbf{P}_cu\|_{L^{32N}}\lesssim\langle t\rangle^{-\frac{3}{4N}}.
	\end{align}
\end{thm}
\begin{rem}
	Conditions \eqref{cond1}, \eqref{cond2} ensures that the solution $u$ is resonance-dominated. In the dispersion-dominated regime, 
	 faster decay may occur, see \cite{ty}.
\end{rem}
\begin{rem}
	 The restriction to $N\in\{1,2\}$ is discussed in Subsection \ref{sp}.
    The treatment of the case $N\geq3$ is left for future work.
\end{rem}

\subsection{Previous results}
The study of this type problem goes back to Sigal in \cite{sigal}, who investigated the instability
of the bound states for nonlinear wave and Sch\"{o}dinger equations. In their seminal work \cite{sw},
Soffer and Weinstein established the first quantitative results for cubic Klein–Gordon equations in three dimensions. 
Assuming the presence of a simple eigenvalue $\omega$ satisfying $\omega<m<3\omega$ and Fermi Golden Rule condition, they showed that, for sufficiently small initial data, the amplitude of the discrete mode decays at a rate of $\mathcal{O}(|t|^{-\frac{1}{4}})$. This 
phenomenon, known as radiation damping, arises from the transfer of energy from the discrete mode to the continuum. Subsequently, 
An and Soffer \cite{as} established the lower bound, showing that the decay rate $|t|^{-\frac{1}{4}}$ is sharp.

In the presence of multiple internal mode, Bambusi and Cuccagna \cite{bc} established scattering in the energy space by constructing a new Birkhoff normal form.
In two important works \cite{lly1,lly2}, Lei, Liu and Yang established sharp decay rates for the discrete modes, covering both the weakly resonant case and the case of multiple, possibly degenerate, eigenvalues.
The quadratic counterpart of the Soffer-Weinstein problem was studied by L\'eger and Pusateri \cite{lp1,lp}, who combined distorted Fourier transform with space-time resonance method to analyze the nonlinear interaction, and obtained the sharp decay rates. 

In one spatial dimension, nonlinear Klein–Gordon equation with internal modes has been studied extensively in connection with the asymptotic stability of kinks.
 Kowalczyk, Martel and Mu\~{n}oz \cite{kmm} proved the asymptotic stability of the $\phi^4$ kink under odd perturbations in the energy space using virial estimates. 
Subsequently, Delort and Masmoudi \cite{dm} obtained explicit decay estimates for odd perturbations of the $\phi^4$ kink of size $\varepsilon$ up to times $|t|\leq\varepsilon^{-4+c}$, for arbitrarily small $c>0$.  Recently, Chen, Diebou, Kairzhan and Pusateri \cite{chen} considered the Klein-Gordon equation with a localized quadratic nonlinearity and a nonlocalized quartic nonlinearity. They given a global description of the dynamics of the
 internal mode and proved scattering for the radiation.

 In two spatial dimensions,  L\"{u}hrmann, Palacios, Pusateri, Schlag and Shahshahani \cite{lppss3,lppss2,lppss1} recently established the asymptotic stability of the degree-one vortex in the abelian Yang--Mills--Higgs model under equivariant perturbations. 
A key ingredient of their proof is a flat-sharp decomposition of the good part of the radiation, which allows them to connect the flat and perturbed Klein-Gordon evolutions.

\subsection{Outline of the proof}\label{sp}
Now we explain the ideas of the proof. We follow the framework developed in \cite{bc,lly1}. We first write
the nonlinear Klein-Gordon equations \eqref{NLKG} as a Hamiltonian system
\begin{align}\label{orih}
	\dot{\xi}=-\mathrm{i} \partial_{\bar{\xi}}H, \quad \dot{f}=-\mathrm{i} \partial_{\bar{f}} H,
\end{align}
with the Hamiltonian
	\begin{align*}
		H &=H_{L}+H_{P}, \\
		H_{L} &= \omega\left|\xi\right|^{2}+\langle\bar{f}, B f\rangle, \\
		H_{P} &=-\frac{1}{4}\int_{\mathbb{R}^{2}} \left(\frac{\xi+\bar{\xi}}{\sqrt{2 \omega}} \varphi(x)+U(x)\right)^4 d x,
	\end{align*} 
	where $\partial_{\bar{f}} H$ is the gradient with respect to the $L^{2}$ metric, and $U=B^{-\frac{1}{2}}(f+\bar{f}) / \sqrt{2} \equiv \mathbf{P}_{c} u$. 

	The refined Birkhoff normal form transformation developed in \cite{lly1} helps us to isolate the key resonance and identify the structure of the remainder. 
	In the new coordinates, still denoted by $(\xi,f)$, the Hamiltonian takes the form
	\begin{align*}
		H^{(2N)}=H_L+Z_0^{(2N)}(\xi)+Z_1^{(2N)}(\xi,\mathbf{f})+\mathcal{R},
	\end{align*}
	where
	\begin{align*}
		&Z_0^{(2N)}(\xi):=\sum_{k=2}^{2N+1}z_k|\xi|^{2k},\quad z_k\in\bR,
		\\ &Z_1^{(2N)}(\xi,\mathbf{f}):=\langle G,f\rangle +\langle \bar{G},\bar{f}\rangle, 
		\\ &G:=\sum_{(\mu, \nu) \in M} \xi^{\mu} \bar{\xi}^{\nu} \Phi_{\mu \nu}(x), \Phi_{\mu \nu} \in \mathcal{S}\left(\mathbb{R}^{2}, \mathbb{C}\right),
	\end{align*}
	with
	\begin{align*}
		M=\{(\mu, \nu)\mid \mu +\nu=2r+1, 1 \leq r \leq 2 N, \omega(\mu-\nu)<-m\} .
	\end{align*}
	Here $\mathcal{R}$ denotes the remainder. The corresponding Hamiltonian equations are
	\begin{equation}
		\begin{cases}
			&\dot{f}  = -\mathrm{i}(B f+\bar{G})-\mathrm{i}\partial_{\bar{f}}\mathcal{R}, \\
		&\dot{\xi}= - \mathrm{i}\omega\xi - \mathrm{i}\partial_{\bar{\xi}}Z^{(2N)}_0-\mathrm{i}\left\langle \partial_{\bar{\xi}}G, f\right\rangle - \mathrm{i}\left\langle \partial_{\bar{\xi} }\bar{G}, \bar{f}\right\rangle -\mathrm{i}\partial_{\bar{\xi}}\mathcal{R}.
		\end{cases} 
	\end{equation}
	After extracting the main terms of the continuous mode, the effective equations of amplitude of the discrete mode can be written as
	\begin{align*}
		\frac{d}{dt}|\xi|^2&=-2\gamma |\xi|^{4N+2}+2\operatorname{Re}(\bar{\xi}\mathcal{R}_{\xi}).
	\end{align*}
	Here $\gamma>0$ by the Fermi Golden Rule condition and $\mathcal{R}_{\xi}$ denotes the error term defined in \eqref{eq:Rxi}.

	To obtain the asymptotic behavior of the amplitude of the discrete mode, we need to control the error term $\mathcal{R}_{\xi}$, which in turn requires 
	 decay estimates of the continuous mode. By Duhamel's formula, we have
	 \begin{align*}
		f(t) &=e^{-\mathrm{i}B t}f(0)+\int_{0}^{t}e^{-\mathrm{i}B (t-s)}(-\mathrm{i}\bar{G}-\mathrm{i}\partial_{\bar{f}}\mathcal{R})ds.
	 \end{align*}
	 The remainder $\partial_{\bar{f}}\mathcal{R}$ is schematically of the form
	 \begin{align}\label{}
		\partial_{\bar{f}}\mathcal{R}=\sum_{\mu+\nu=2}\xi^{\mu}\bar{\xi}^{\nu}(\Psi B^{-1/2}f)+B^{-1/2}(B^{-1/2}f+B^{-1/2}\bar{f})^3+\cdots, \quad \Psi\in\mathcal{S}(\bR^2,\mathbb{C}).
	 \end{align}
	 The error terms in $f$ can thus be expressed by
	 \begin{align*}
		\hat{\mathcal{R}}_f=&-\mathrm{i}\sum_{\mu+\nu=2}\int_{0}^{t}e^{-\mathrm{i}B (t-s)}\xi^{\mu}\bar{\xi}^{\nu}(\Psi B^{-1/2}f)ds 
		\\ &-\mathrm{i}\int_{0}^{t}e^{-\mathrm{i}B (t-s)}B^{-1/2}(B^{-1/2}f+B^{-1/2}\bar{f})^3 ds 
		+\cdots\\ &=\hat{\mathcal{R}}_{f,1}+\hat{\mathcal{R}}_{f,2}+\cdots.
	 \end{align*}
	 Following the method developed in \cite{lly1}, we seek to control $\|B^{-1/2}f\|_{L^{p'}}$ and  $\|\langle x \rangle^{-\sigma}B^{1/2}f\|_{L^{q'}}$, and we expect $\|B^{-1/2}f\|_{L^{p'}}$ decays like $\mathcal{O}(|t|^{-\frac{2N+1}{4N}})$ in view of \eqref{f expansion}. 
	 To avoid a loss of derivatives in estimating the cubic terms, we take $q'=4$.
	 By \cref{Lp-Lp'}, we have
	 \begin{align*}
		\|B^{-1/2}\hat{\mathcal{R}}_{f,1}\|_{L^{p'}}\lesssim\int_{0}^{t}\langle t-s\rangle^{-1+\frac{2}{p'}}|\xi(s)|^2\bigl(\|B^{-1/2}f\|_{L^{p'}}+\|\langle x \rangle^{-\sigma}B^{1/2}f\|_{L^{4}}\bigr)ds.
	 \end{align*}
	 Here the main difficulty is that the  dispersive estimates are weaker in two dimensions than in three, so the convolution kernel is not integrable in time. 
	Nevertheless, in view of the expected decay $|\xi|=\mathcal{O}(|t|^{-\frac{1}{4N}})$, the estimates can be closed provided that $p'>4N$ and $\|\langle x\rangle^{-\sigma}B^{1/2}f\|_{L^4}=\mathcal{O}(|t|^{-k})$ for some $k>\frac{2N-1}{4N}+\frac{2}{p'}$.
	 
	On the other hand, applying \cref{Lp-Lp'} to  $\hat{\mathcal{R}}_{f,2}$, we obtain
	 \begin{align*}
		\|B^{1/2}\hat{\mathcal{R}}_{f,2}\|_{L^4}&\lesssim\int_{0}^{t}\langle t-s \rangle^{-\frac{1}{2}}\|B^{-1/2}(B^{-1/2}f+B^{-1/2}\bar{f})^3\|_{W^{1,\frac{4}{3}}}ds 
		 \\ &\lesssim\int_{0}^{t}\langle t-s \rangle^{-\frac{1}{2}} \|B^{1/2}f\|_{L^2}^{\frac{3p'-12}{2p'-4}}\|B^{-1/2}f\|_{L^{p'}}^{\frac{3p'}{2p'-4}}ds.
	 \end{align*}
	 Using the expected decay of $\|B^{-1/2}f\|_{L^{p'}}$, the above estimate suggests a decay rate of $|t|^{-\frac{3p'}{2p'-4}\frac{2N+1}{4N}+\frac{1}{2}}$ for $\|\langle x \rangle^{-\sigma}B^{1/2}f\|_{L^{4}}$. 
	To close the estimates, we therefore need to choose $p'>4N$ such that
	 \begin{align*}
		\frac{3p'}{2p'-4}\frac{2N+1}{4N}-\frac{1}{2}>\frac{2N-1}{4N}+\frac{2}{p'} \iff (\frac{5}{4N}-\frac{1}{2})p'^2-\frac{p'}{N}+8>0,
	 \end{align*}
	 which is possible only for $N\in\{1,2\}$. 

	 Another technical issue in two dimensions is to estimate the contribution of $G$. Since
	 \begin{align*}
		G=\bar{\xi}^{2N+1}\Phi_{0,2N+1}+\mathcal{O}(|\xi|^{2N+3}),
	 \end{align*}
	 a direct application of \cref{Lp-Lp'} only gives
	 \begin{align*}
		\|B^{-1/2}\int_{0}^{t}e^{-\mathrm{i}B (t-s)}\bar{G}ds\|_{L^{p'}} \lesssim \langle t\rangle^{-\frac{2N+1}{4N}+\frac{2}{p'}},
	 \end{align*}
	 which is not sufficient to close the estimates. To overcome this difficulty, we first use the asymptotic expansion of the free Klein-Gordon evolution to 
	 obtain the desired estimates in the absence of a potential and then transfer these estimates to the perturbed evolution by means of the wave operators.

\subsection{Structure of the paper}
The paper is organized as follows. In Section \ref{pre}, we recall some properties of the wave operator, collect
 several useful estimates and present results on global existence and energy conservation for the nonlinear Klein–Gordon equation.
 In Section \ref{nfr}, we introduce the Birkhoff normal form and derive the effective equation.
  In Section \ref{dm}, we analyze the ODE system governing discrete mode. Section \ref{cm} is devoted to 
  estimates for the error terms and the continuous mode. Finally, in Section \ref{last}, we prove the main result.

\subsection{Notation and conventions}    
Throughout our paper, $C$ denotes a positive absolute constant that may vary from line to line. We denote by $K$
the constant appearing in the bootstrap assumptions \eqref{rxi}, \eqref{bt}, and by $K_1= K_1(K)$ a constant depending on $K$. We fix a sufficiently small constant $\delta>0$ satisfying $0<\delta<\frac{1}{100N^2}$.

We write $a\lesssim b$ when $a\leq C b$ for some absolute constant $C>0$ and $a\approx b$ if 
$a\lesssim b$ and $b\lesssim a$. We use the following bracket notation
\begin{align*}
	\langle t \rangle=(1+t^2)^{\frac{1}{2}}.
\end{align*}

For functions $f,g:\bR^2\to\bC$, we denote $\langle f,g\rangle=\int_{\bR^2}fg dx$. 
We denote by $\mathcal{S}(\bR^2,\bC)$ the space of complex-valued Schwartz functions and define the weighted Sobolev space
 $$H^{k, s}\left(\mathbb{R}^{2}, \mathbb{C}\right)=\left\{f: \mathbb{R}^{2} \rightarrow \mathbb{C} \text { s.t. }\|f\|_{H^{s, k}}:=\left\|\langle x\rangle^{s}(-\Delta+1)^{k / 2} f\right\|_{L^{2}}<\infty\right\}.$$

\section{Preliminaries}\label{pre}
In this section, we recall some basic properties of the wave operators, provide decay estimates for the Klein-Gordon equation
with potential, and collect the global well-posedness theory of the nonlinear Klein-Gordon equation \eqref{NLKG}.
\subsection{Wave operator}
	\begin{defn}[The wave operator]\label{wp}
		Assume that $V(x)$  satisfies (V1), (V2).
		Let $A_0=-\Delta$ and $A=-\Delta+V$ denote the free and perturbed Schr\"odinger operators, respectively. The wave operator is defined by the strong limit in $L^2$
		\begin{align*}
			\mathcal{W} = \lim_{t\to\infty}e^{\mathrm{i}tA}
			e^{-\mathrm{i}tA_0},
		\end{align*}
	\end{defn}

	The following classical properties of the wave operator can be found in \cite{agm,wed,K}.
	\begin{lem}\label{wpe}
		The wave operator $\mathcal{W}:L^2(\bR^2)\to \mathbf{P}_cL^2(\bR^2)$ is unitary and satisfies the following properties:
		\begin{enumerate}
			\item For any bounded Borel function $a$, we have
			\begin{align*}
				a(A)\mathbf{P}_c=\mathcal{W}a(A_0)\mathcal{W}^*.
			\end{align*}
			\item Both $\mathcal{W}$ and $\mathcal{W}^*$ extend to bounded operators 
		on the Sobolev space $W^{s,p}(\bR^2)$ for
		any $s\in \bZ_+$ and $p\in(1,\infty)$.
		\end{enumerate}
	\end{lem}
	\subsection{Linear decay estimates}
   We first	state the $L^p-L^{p'}$ dispersive estimates. For the free Klein-Gordon case, these follow by interpolating the $L^1- L^{\infty}$
   estimate and the conservation of $L^2$ norm. The corresponding estimates in the presence of a potential are then obtained by \cref{wpe}, see \cite{jss,rs}.
	\begin{lem}[$L^p$ dispersive estimates]\label{Lp-Lp'}
		Assume that $V(x)$ satisfies the hypothesis of \cref{wp}. Let $1<p\le 2$, $\frac 1p+\frac{1}{p'}=1$, $0\le \theta \le 1$, $l=0,1$,  and $s= (3+\theta)(\frac 12-\frac{1}{p'})$. Then
		\begin{equation*}
			\|\mathrm{e}^{\mathrm{i}Bt}B^{-l}\mathbf{P}_{\mathrm{c}}\psi\|_{l,p'}\lesssim |t|^{-(1+ \theta)(\frac12-\frac{1}{p'})}\|\psi\|_{s,p}, \quad |t|\ge 1,
		\end{equation*}
		and
		\begin{equation*}
			\|\mathrm{e}^{\mathrm{i}Bt}B^{-l}\mathbf{P}_{\mathrm{c}}\psi\|_{l,p'}\lesssim |t|^{-(1- \theta)(\frac12-\frac{1}{p'})}\|\psi\|_{s,p}, \quad 0<|t|\le 1.
		\end{equation*}
	\end{lem}
We will also need the following weighted decay estimate. In the absence of a threshold resonance, the Klein–Gordon evolution with a generic potential exhibits faster weighted decay than in the free case.
	\begin{lem}[Weighted $L^2$ estimate]\label{Weighted-L2} Assume that $V(x)$ satisfies the hypothesis of \cref{wp}.
		Then, for $l=0,1$ and $\sigma>\frac{5}{2}$,
		\begin{equation*} 
			\left\|\langle x\rangle^{-\sigma} \mathrm{e}^{\mathrm{i} B t}B^{-l} \mathbf{P}_{\mathrm{c}}\langle x\rangle^{-\sigma} \psi\right\|_{l,2} \lesssim \langle t\rangle ^{-1}\bigl(\log (2+|t|)\bigr)^{-2}\|\psi\|_{2}.
		\end{equation*}		
	\end{lem}
This estimate was established by Kopylova and Komech, see \cite{kk}. Interpolating it with the $L^1-L^{\infty}$ estimate, we obtain the following weighted $L^p-L^{p'}$ estimates.
	\begin{lem}[Weighted $L^p$ estimate]\label{Weighted-Lp} Assume that $V(x)$ satisfies the hypothesis of \cref{wp}. Let $1<p\le 2$, $\frac 1p+\frac{1}{p'}=1$, $0\le \theta \le 1$, $l=0,1$,  and $s= (3+\theta)(\frac 12-\frac{1}{p'})$.  Then, for $\sigma>\frac 52$, 
		\begin{equation*}
			\left\|\langle x\rangle^{-\sigma} \mathrm{e}^{\mathrm{i} B t}B^{-l} \mathbf{P}_{\mathrm{c}}\langle x\rangle^{-\sigma} \psi\right\|_{l,p'}\lesssim |t|^{-(1+\theta)(\frac12-\frac{1}{p'})-\frac{2}{p'}}\bigl(\log (2+|t|)\bigr)^{-\frac{4}{p'}}\|\psi\|_{s,p}, \quad |t|\ge 1,
		\end{equation*}
		and
		\begin{equation*}
			\left\|\langle x\rangle^{-\sigma} \mathrm{e}^{\mathrm{i} B t}B^{-l} \mathbf{P}_{\mathrm{c}}\langle x\rangle^{-\sigma} \psi\right\|_{l,p'}\lesssim |t|^{-(1-\theta)(\frac12-\frac{1}{p'})}\|\psi\|_{s,p}, \quad 0<|t|\leq 1.
		\end{equation*}	
	\end{lem}
	Finally, to control the remainder terms in the continuous mode, we need the following local decay estimates for singular resolvents which were proved in \cite{sw}; see also \cite{chen,lp}.
    \begin{lem}[Decay estimates for singular resolvents]\label{lem-singular-resolvents}
		Assume that $V(x)$ satisfies the hypothesis of \cref{wp}. Let $\sigma>3$. Then for any $\Lambda>m$ in the continuous spectrum of $B$ and $l=1,2$, we have
		\begin{align*}
			&\left\|\langle x\rangle^{-\sigma} \mathrm{e}^{\mathrm{i} B t}(B-\Lambda+\mathrm{i} 0)^{-l} \mathbf{P}_{\mathrm{c}}\langle x\rangle^{-\sigma} \psi\right\|_{2} \lesssim \langle t\rangle^{-1}\|\psi\|_{1,2}, \quad t>0,\\	
			&\left\|\langle x\rangle^{-\sigma} \mathrm{e}^{\mathrm{i} B t}(B-\Lambda-\mathrm{i} 0)^{-l} \mathbf{P}_{\mathrm{c}}\langle x\rangle^{-\sigma} \psi\right\|_{2} \lesssim \langle t\rangle^{-1}\|\psi\|_{1,2}, \quad t<0.
		\end{align*}
	\end{lem}
	\subsection{Global well-posedness and energy conservation}
	The following global well-posedness result is classical, see \cite{ct}.
	\begin{thm}\label{global}
		Assume $V \in L^{p}$ with $p>3 / 2$. Then, there exists $\epsilon_{0}>0$ and $C>0$, such that for any $\left\|\left(u_{0}, u_{1}\right)\right\|_{H^{1} \times L^{2}} \leq \epsilon<\epsilon_{0}$, equation \eqref{NLKG} admits a unique global solution
		$u \in C^{0}\left(\mathbb{R}; H^{1}\right) \cap C^{1}\left(\mathbb{R}; L^{2}\right)$
		such that $(u(0), \partial_{t}u(0))=\left(u_{0}, u_{1}\right)$. Furthermore, the map $\left(u_{0}, u_{1}\right) \mapsto (u(t), \partial_{t}u(t))$ is continuous from the ball $\left\|\left(u_{0}, u_{1}\right)\right\|_{H^{1} \times L^{2}}<\epsilon_{0}$ to $C^{0}\left(I; H^{1}\right) \times C^{0}\left(I; L^{2}\right)$ for any bounded interval $I$. Moreover, the energy 
		\begin{align*}
			\mathcal{E}[u,\partial_{t} u]\equiv \frac12\int (\partial_t u)^2 + |\nabla u|^2 + m^2 u^2 + V(x)u^2 dx - \frac{1}{4}  \int u^4 dx.
		\end{align*}
		is conserved and
		$$
		\sup_{t\in\bR}\|(u(t), \partial_tu(t))\|_{H^{1} \times L^{2}} \leq C\left\|\left(u_{0}, u_{1}\right)\right\|_{H^{1} \times L^{2}} .
		$$
	\end{thm}
	\section{Normal form reduction}\label{nfr}
In this section, we first formulate the Klein-Gordon equation in Hamiltonian form.  Then we introduce the normal form transformation
which is obtained in \cite{bc,lly1,lly2} to isolate the resonant terms. Finally, we derive the effective equations that will be used
in the subsequent analysis.

	\subsection{Hamiltonian structure}	
	We recall the Hamiltonian formulation of the two-dimensional cubic Klein-Gordon equation 
	\begin{align}
		\partial_t^2u-\Delta u+V u+m^{2} u =  u^3, \quad(t, x) \in \mathbb{R} \times \mathbb{R}^{2}. 
	\end{align}
	Consider the phase space $H^{1}\left(\mathbb{R}^{2}, \mathbb{R}\right) \times L^{2}\left(\mathbb{R}^{2}, \mathbb{R}\right)$ equipped with the standard symplectic form
	$$
	\Omega\left(\left(u_{1}, v_{1}\right) ;\left(u_{2}, v_{2}\right)\right):=\left\langle u_{1}, v_{2}\right\rangle_{L^{2}}-\left\langle u_{2}, v_{1}\right\rangle_{L^{2}}
	$$
	The Hamiltonian is given by
	$$
	\begin{aligned}
		H &=H_{L}+H_{P}, \\
		H_{L} &:=\int_{\mathbb{R}^{2}} \frac{1}{2}\left(v^{2}+|\nabla u|^{2}+V u^{2}+m^{2} u^{2}\right) d x, \\
		H_{P} &:= -\frac{1}{4} \int_{\mathbb{R}^{2}}u^4  d x.
	\end{aligned}
	$$ 
	The corresponding Hamilton equations are
	\begin{align*}
		\dot u=\nabla_vH,\qquad
        \dot v=-\nabla_uH,
	\end{align*}
or equivalently,
\begin{align*}
	\dot u=v,\qquad
\dot v=\Delta u-Vu-m^2u+u^3.
\end{align*}
	We decompose
	 $$u= q \varphi + \mathbf{P}_c u, \quad v= p  \varphi + \mathbf{P}_c v,$$
	with a slightly abuse of notations, from now on we denote
	$$
	B:=\mathbf{P}_c\left(-\Delta+V+m^{2}\right)^{1 / 2} \mathbf{P}_c,
	$$
	and introduce the complex variables
	\begin{equation}
		\xi:=\frac{q \sqrt{\omega}+\mathrm{i} \frac{p}{\sqrt{\omega}}}{\sqrt{2}}, \quad f:=\frac{B^{1 / 2} \mathbf{P}_c u+\mathrm{i} B^{-1 / 2} \mathbf{P}_c v}{\sqrt{2}}.
	\end{equation}
	In these coordinates, the symplectic form becomes
	$$
	\begin{array}{r}
		\Omega\left(\left(\xi^{(1)}, f^{(1)}\right) ;\left(\xi^{(2)}, f^{(2)}\right)\right)=2 \operatorname{Re}\left[\mathrm{i}\left( \xi^{(1)} \bar{\xi}^{(2)}+\left\langle f^{(1)}, \bar{f}^{(2)}\right\rangle\right)\right] \\
		=-\mathrm{i} \left(\bar{\xi}^{(1)} \xi^{(2)}-\xi^{(1)} \bar{\xi}^{(2)}\right)-\mathrm{i}\left(\left\langle f^{(2)}, \bar{f}^{(1)}\right\rangle-\left\langle f^{(1)}, \bar{f}^{(2)}\right\rangle\right)
	\end{array}
	$$
	and the Hamilton equations take the form
	$$
	\dot{\xi}=-\mathrm{i} \frac{\partial H}{\partial \bar{\xi}}, \quad \dot{f}=-\mathrm{i} \nabla_{\bar{f}} H.
	$$
	where
	$$
	\begin{gathered}
		H_{L}= \omega\left|\xi\right|^{2}+\langle\bar{f}, B f\rangle, \\
		H_{P}(\xi, f)=-\frac{1}{4}\int_{\mathbb{R}^{2}} \left( \frac{\xi+\bar{\xi}}{\sqrt{2 \omega}} \varphi(x)+U(x)\right)^4 d x,
	\end{gathered}
	$$
	with $U=B^{-\frac{1}{2}}(f+\bar{f}) / \sqrt{2} \equiv \mathbf{P}_{c} u$.
	The Hamiltonian vector field $X_{H}$ of associated with $H$ is given by
	$$
	X_{H}(\xi, \bar{\xi}, f, \bar{f})=\left(-\mathrm{i} \frac{\partial H}{\partial \bar{\xi}}, \mathrm{i} \frac{\partial H}{\partial \xi},-\mathrm{i} \nabla_{\bar{f}} H, \mathrm{i} \nabla_{f} H\right).
	$$
	The corresponding Poisson bracket is given by
	$$
	\begin{aligned}
		\{H, K\}:=& \mathrm{i} \left(\frac{\partial H}{\partial \xi} \frac{\partial K}{\partial \bar{\xi}}-\frac{\partial H}{\partial \bar{\xi}} \frac{\partial K}{\partial \xi}\right) \\
		&+\mathrm{i}\left\langle\nabla_{f} H, \nabla_{\bar{f}} K\right\rangle-\mathrm{i}\left\langle\nabla_{\bar{f}} H, \nabla_{f} K\right\rangle .
	\end{aligned}
	$$
	We denote $z=(\xi,f), \mathbf{f}=(f,\bar{f}),$ and $\mathcal{P}^{k, s}=\mathbb{C} \times \mathbf{P}_{c} H^{k, s}\left(\mathbb{R}^{2}, \mathbb{C}\right)$ for simplicity.

	\subsection{Normal form transformation}
		Consider a function $\chi$ of the form
	\begin{align}\label{eq:chi}
		\chi(z) \equiv \chi(\xi, f)=\chi_0(\xi, \bar{\xi})+\sum_{|\mu|+|\nu|=M_0+1} \xi^\mu \overline{\xi^\nu} \int_{\mathbb{R}^2} \mathbf{\Phi}_{\mu \nu} \cdot \mathbf{f} d x
	\end{align}
	where $\mathbf{\Phi}_{\mu \nu} \cdot \mathbf{f}:=\Phi_{\mu \nu} f+\Psi_{\mu\nu} \bar{f}$ with $\Phi_{\mu \nu}, \Psi_{\mu \nu} \in \mathcal{S}\left(\mathbb{R}^2, \mathbb{C}\right)$ and where $\chi_0$ is a homogeneous polynomial of degree $M_0+2$. The Hamiltonian vector field satisfies $X_\chi \in C^{\infty}\left(\mathcal{P}^{-\kappa,-s}, \mathcal{P}^{k, \tau}\right)$ for any $k, \kappa, s, \tau \geq 0$. Moreover we have
	\begin{align}\label{eq:X-chi}
		\left\|X_\chi(z)\right\|_{\mathcal{P}^{k, \tau}} \leq C_{k, s, \kappa, \tau}\|z\|_{\mathcal{P}^{-\kappa,-s}}^{M_0+1} .
	\end{align}
	Since $X_\chi$ is a smooth polynomial it is also analytic. Denote by $\phi^t$ the flow generated by $X_\chi$. For fixed $\kappa, s,$ by \eqref{eq:X-chi} $\phi^t$ is well defined up to any fixed time $\bar{t}$, in a sufficiently small neighborhood $\mathcal{U}^{-\kappa,-s}\subset \mathcal{P}^{-\kappa,-s}$ of the origin. Set $\phi:=\left.\phi^1 \equiv \phi^t\right|_{t=1}$. The canonical transformation $\phi$ will be called the Lie transform generated by $\chi$.
	
		\begin{defn}\label{def:normalform}
		A polynomial $Z$ is said to be in normal form of degree $2r$ for any $r\geq 2$ if it admits a decomposition
		\begin{align*}
		Z=Z_{0}(\xi)+Z_{1}(\xi,\mathbf{f}),
		\end{align*}
		where 
		\begin{align*}
			Z_0(\xi)&=\sum_{k=2}^{r}z_k|\xi|^{2k}, \quad z_k\in\bR,
			\\ Z_1(\xi,\mathbf{f})&=\langle G, f \rangle + \langle \bar{G}, \bar{f} \rangle,
		\end{align*}
		and
		\begin{align*}
			\\ G&=\sum_{(\mu,\nu)\in M} \xi^{\mu} \bar{\xi}^{\nu}\Phi_{\mu\nu}, \quad
			\Phi_{\mu\nu}\in \mathcal{S}(\bR^2,\bC),
		\end{align*}
		with
		\begin{align*}
			M=\{ (\mu,\nu)\mid\mu+\nu=2k-1, 2\leq k\leq r, \omega(\mu-\nu)<-m\}.
		\end{align*}
	    \end{defn}
	
	The following normal form transformation was first obtained in the three-dimensional setting in \cite{bc}. A refined version which gives the explicit forms of cofficients appearing in error terms was subsequently established in \cite{lly1}. Since the proof in two dimensions
is analogous to that in three dimensions, we state the result without proof.
		\begin{thm}\label{nft}
        For any $n>0,s>0$ and any integer $r$ with $0 \leq r \leq 2 N$, there exist open neighborhoods of the origin $\mathcal{U}_{r, n, s} \subset \mathcal{P}^{1 / 2,0}$, $\mathcal{U}_{r}^{-n,-s} \subset \mathcal{P}^{-n,-s}$, and an analytic canonical transformation $\mathcal{T}_{r}: \mathcal{U}_{r, n, s} \rightarrow \mathcal{P}^{1 / 2,0}$, such that $\mathcal{T}_{r}$ puts the system in normal form up to order $2r+4$. More precisely, we have
		\begin{align*}
		H^{(r)}:=H \circ \mathcal{T}_{r}=H_{L}+Z^{(r)}+\mathcal{R}^{(r)}
		\end{align*}
		where:
		(i) $Z^{(r)}$ is a polynomial of degree $2r+2$ which is in normal form,\\
		%furthermore, when we expand $$Z_{1}^{(r)}(\xi, f)=\sum_{\substack{\mu, \nu,\\ \omega\cdot(\mu-\nu)<-m}} \xi^{\mu} \bar{\xi}^{\nu} \int_{\mathbb{R}^{3}} \Phi_{\mu \nu} f d x+\sum_{\substack{\mu, \nu,\\ \omega\cdot(\nu-\mu)>m}} \bar{\xi}^{\mu} \xi^{\nu} \int_{\mathbb{R}^{3}} \bar{\Phi}_{\mu \nu} \bar{f} d x,$$we have, $\varphi^{\mu}=\prod_{j} \varphi_{j}^{\mu_{j}}$, $\omega^{\mu}=\prod_{j} \omega_{j}^{\mu_{j}}$, and $$\mathcal{S}\left(\mathbb{R}^{3}, \mathbb{C}\right) \ni \Phi_{\mu 0}=\frac{2^{-\frac{|\mu|}{2}}}{\mu !} \beta_{|\mu|+1} \frac{B^{-\frac{1}{2}}\left(\varphi^{\mu}\right)(x)}{\sqrt{\omega^{\mu}}}+\tilde{\Phi}_{\mu 0}$$with $\tilde{\Phi}_{\mu 0}=\tilde{\Phi}_{\mu 0}\left(m, \beta_{4}, \ldots, \beta_{|\mu|}\right)$ piecewise smooth in $\left(m, \beta_{4}, \ldots, \beta_{|\mu|}\right)$, with values in $\mathcal{S}\left(\mathbb{R}^{3}, \mathbb{C}\right)$; the functions $\Phi_{\mu \nu}(x)\in \mathcal{S}\left(\mathbb{R}^{3}, \mathbb{C}^{2}\right)$;
		(ii) $I-\mathcal{T}_{r}$ extends into an analytic map from $\mathcal{U}_{r}^{-n,-s}$ to $\mathcal{P}^{n, s}$ and
		$$
		\left\|z-\mathcal{T}_{r}(z)\right\|_{\mathcal{P}^{n, s}} \lesssim \|z\|_{\mathcal{P}^{-n,-s}}^{3}.
		$$
		(iii) we have $\mathcal{R}^{(r)}=\sum_{d=0}^{5} \mathcal{R}_{d}^{(r)}$ with the following properties: \\
		(iii.0) we have
		$$
		\mathcal{R}_{0}^{(r)}=\sum_{\mu+\nu=2r+4} a_{\mu \nu}^{(r)}\left(\xi\right) \xi^{\mu} \bar{\xi}^{\nu}  
		$$
		where $a_{\mu \nu}^{(r)}\in C^{\infty}(\mathbb{C}), \overline{a_{\mu \nu}^{(r)}}= a_{\nu\mu}^{(r)}$ satisfying the following expansion with a sufficiently large integer $M^\star>0$:
		\begin{equation}\label{eq:R0-coef}
			a_{\mu \nu}^{(r)}(\xi)=\sum_{k=0}^{M^\star}\sum_{|\alpha+\beta|=2k}a^{(r)}_{\mu \nu \alpha \beta} \xi^{\alpha}\bar{\xi}^{\beta},
		\end{equation}
		(iii.1) we have
		$$
		\mathcal{R}_{1}^{(r)}=\sum_{\mu+\nu=2r+3} \xi^{\mu} \bar{\xi}^{\nu} \int_{\mathbb{R}^{2}} \mathbf{\Phi}_{\mu \nu}^{(r)}\left(x, \xi\right) \cdot  \mathbf{f}(x) d x
		$$
		where the map
		$$
		\mathbb{C}  \ni \xi \longmapsto \mathbf{\Phi}_{\mu \nu}^{(r)}(\cdot, \xi) \in\left(H^{n, s}\right)^{2} \text { is } C^{\infty}, \quad \mathbf{\Phi}_{\mu \nu}^{(r)}= (\Phi_{\mu \nu}^{(r)},\overline{\Phi_{\nu \mu}^{(r)}})
		$$
		satisfying the following expansion:
		\begin{equation}\label{eq:R1-coef}	
			\mathbf{\Phi}_{\mu \nu}^{(r)}(\cdot, \xi)=\sum_{k=0}^{M^\star}\sum_{|\alpha+\beta|=2k} \mathbf{\Phi}^{(r)}_{\mu \nu \alpha \beta}(x) \xi^{\alpha}\bar{\xi}^{\beta}
			%+\sum_{k=1}\sum_{|\alpha+\beta|=2k-1}b'_{\mu \nu \alpha\beta}\tilde{\Lambda}_{\mu \nu \alpha \beta}\xi^{\alpha}\bar{\xi}^{\beta}\int \tilde{\Phi}_{\mu\nu\alpha\beta}fdx
		\end{equation}
		with $\mathbf{\Phi}^{(r)}_{\mu \nu \alpha \beta}(x) \in \mathcal{S}\left(\mathbb{R}^{2}, \mathbb{C}\right)$.\\
		(iii.2-4) for $d=2,3,4$, we have
		\begin{equation}\label{eq:Rd}
			\mathcal{R}_{d}^{(r)}= \int_{\mathbb{R}^{2}} F_{d}^{(r)}\left(x, z\right)[U(x)]^{d} d x + \sum_{k} \prod_{l=1}^{d}\int_{\mathbb{R}^{2}} \mathbf{\Lambda}_{dlk}^{(r)}(x,z)\cdot\mathbf{f} d x,
		\end{equation}
		where $F_{4}^{(r)}\equiv -\frac{1}{4};$ for $d=2,3,$
		%		the map
		%		$$
		%		\mathcal{U}^{-n,-s}  \ni z \longmapsto (F_{d}^{(r)}(\cdot, z), \mathbf{\Lambda}_{dlk}^{(r)}(\cdot, z)) \in (H^{n, s}\left(\mathbb{R}^{3}, \mathbb{C}\right))^3 \text { is } C^{\infty},
		%		$$
		$F_{d}^{(r)}(x, z) \in\mathbb{R}$ is a linear combination of terms of the form
		\begin{align}\label{eq:Rd-coef-F}
			\sum_{k= 0}^{M^\star}\sum_{i=0}^k\sum_{\mu+\nu= 4-d + 2k - i}  \xi^\mu\overline{\xi^\nu}\prod_{j=1}^i \int \mathbf{\Phi}^{ij}_{\mu\nu}(x) \cdot \mathbf{f} dx \Psi^{i}_{\mu\nu}(x),
		\end{align}
		and $\mathbf{\Lambda}_{dlk}^{(r)}(x, z)= (\Lambda_{dlk}^{(r)},\overline{\Lambda_{dlk}^{(r)}}) \ (d=2,3,4)$ is a linear combination of terms of the form
		\begin{align}\label{eq:Rd-coef-lambda}
			\sum_{k= 0}^{M^\star}\sum_{i=0}^k\sum_{\mu+\nu= 1 + 2k - i}  \xi^\mu\overline{\xi^\nu}\prod_{j=1}^i \int \tilde{\mathbf{\Phi}}^{ij}_{\mu\nu}(x) \cdot \mathbf{f} dx\tilde{\Psi}^{i}_{\mu\nu}(x),
		\end{align}
		with 
		$\mathbf{\Phi}^{ij}_{\mu\nu}(x),  \tilde{\mathbf{\Phi}}^{ij}_{\mu\nu}(x),
		\Psi^{i}_{\mu\nu}(x), \tilde{\Psi}^{i}_{\mu\nu}(x) \in \mathcal{S}\left(\mathbb{R}^{2}, \mathbb{C}\right),$ and the sum over index $k$ in \eqref{eq:Rd} is a finite sum.\\
		%\begin{align}\label{eq:Rd-coef}
		%	\left\|F_{d}^{(r)}(\cdot, z)\right\|_{H^{n, s}\left(\mathbb{R}^{3}, \mathbb{C}\right)} \lesssim C|\xi|^{4-d}, \quad \left\|\mathbf{\Lambda}_{dlk}^{(r)}(\cdot, z))\right\|_{H^{n, s}\left(\mathbb{R}^{3}, \mathbb{C}\right)} \lesssim |\xi|.
		%\end{align}
		\iffalse
		(iii.4) for $d=4$, we have
		$$
		\mathcal{R}_{4}^{(r)}= \int_{\mathbb{R}^{3}} [U(x)]^{4} d x + \sum_{k} \prod_{l=1}^{4}\int_{\mathbb{R}^{3}} \mathbf{\Lambda}_{4lk}^{(r)}(x,z)\cdot\mathbf{f} d x,
		$$
		where the map
		$$
		\mathcal{U}^{-n,-s}  \ni z \longmapsto  \mathbf{\Lambda}_{4lk}^{(r)}(\cdot, z)) \in (H^{n, s}\left(\mathbb{R}^{3}, \mathbb{C}\right))^2 \text { is } C^{\infty},
		$$ and $\mathbf{\Lambda}_{4lk}^{(r)}(x, z)$ is a linear combination of terms of the form
		\begin{align}\label{eq:R4-coef}
			\sum_{k= 0}^{M^\star}\sum_{i=0}^k\sum_{\mu+\nu= 1 + 2k - i} a^{(r)}_{i\mu\nu} \xi^\mu\overline{\xi^\nu}\prod_{j=1}^i \int \mathbf{\Phi}^{ij}_{\mu\nu}(x) \cdot \mathbf{f} dx,
		\end{align}
		\fi
		(iii.5) for $d=5$, we have
		$$\left\|\nabla_{z,\bar{z}}\mathcal{R}_{5}^{(r)}\right\|_{\left(\mathcal{P}^{n, s}\right)^2}\lesssim |\xi|^{M^\star}.$$
		
	\end{thm}
	\begin{rem}\label{nfte}
		For $f\in X=W^{2,2}\left(\mathbb{R}^{2}, \mathbb{C}\right)\cap W^{2,1}\left(\mathbb{R}^{2}, \mathbb{C}\right),$ since $H^{k, s}\left(\mathbb{R}^{2}, \mathbb{C}\right) \subset X$ for $k, s$ large, we also have 
		$$
		\left\|(\xi, f)-\mathcal{T}_{r}(\xi, f)\right\|_{\mathbb{C} \times X} \lesssim \|(\xi, f)\|_{\mathcal{P}^{-n,-s}}^{3}.
		$$ 
	\end{rem}

	\subsection{Derivation of the effective equation}\label{Sec-isolation of the key resonant}
	Applying \cref{nft} with $r=2N$, we obtain the new Hamiltonian 
	\begin{align*}
		H = H_L(\xi,\mathbf{f}) + Z_0(\xi) + Z_1(\xi,\mathbf{f}) + \mathcal{R},
	\end{align*}
	where
    $$ Z_0(\xi) : = \sum_{k=2}^{2N+1}z_k |\xi|^{2k},
	$$
	and
	$$ Z_1(\xi,\mathbf{f}) : = \langle G, f \rangle + \langle \bar{G}, \bar{f} \rangle, $$
	$$
	G:=\sum_{(\mu, \nu) \in M} \xi^{\mu} \bar{\xi}^{\nu} \Phi_{\mu \nu}(x), \Phi_{\mu \nu} \in \mathcal{S}\left(\mathbb{R}^{2}, \mathbb{C}\right),
	$$
	with 
	$$
	M=\{(\mu, \nu)\mid \mu +\nu=2r+1, 1\leq r \leq 2 N, \omega(\mu-\nu)<-m\} .
	$$
	Then, the corresponding Hamiltonian equations are
	\begin{equation}\label{HKG}
		\begin{cases}
			&\dot{f}  = -\mathrm{i}(B f+\bar{G})-\mathrm{i}\partial_{\bar{f}}\mathcal{R}, \\
		&\dot{\xi}= - \mathrm{i}\omega\xi - \mathrm{i}\partial_{\bar{\xi}}Z_0-\mathrm{i}\left\langle \partial_{\bar{\xi}}G, f\right\rangle - \mathrm{i}\left\langle \partial_{\bar{\xi} }\bar{G}, \bar{f}\right\rangle -\mathrm{i}\partial_{\bar{\xi}}\mathcal{R}.
		\\ &\xi(0)=\xi_0, \quad f(0,x)=f_0(x),
		\end{cases} 
	\end{equation}
	By \cref{global} and \cref{nfte}, the above equation admits a unique global solution for sufficiently small initial data. Moreover, the solution satisfies
	\begin{align*}
		\sup_{t\in \bR}\bigl(|\xi(t)|+\|B^{1/2}f\|_{L^2}\bigr)\lesssim |\xi_0|+\|B^{1/2}f_0\|_{L^2}.
	\end{align*}
    We first state the following version of \cref{thm} for the transformed system. The original theorem will then follow by
    reversing the normal form transformation.
	\begin{thm}\label{thm2}
		Let $C_1$ be a positive constant. Under the hypothesis of \cref{thm}, there exists a
		small constant $\varepsilon_1>0$ such that if the initial data $(\xi_0,f_0)$ satisfying
		\begin{align}
			&|\xi_0|\leq\varepsilon_1,
			\\ &\|B^{-1/2}f_0\|_{X}\leq C_1|\xi_0|.\label{cond}
		\end{align}
		Then equation \eqref{HKG} has a unique global solution $(\xi, f)$ such that the following hold:
		\begin{align*}
			\frac{1}{2}\frac{|\xi_0|}{(1+4N\gamma|\xi_0|^{4N}t)^{\frac{1}{4N}}}\leq|\xi(t)|\leq\frac{3}{2}\frac{|\xi_0|}{(1+4N\gamma|\xi_0|^{4N}t)^{\frac{1}{4N}}},
		\end{align*}
		and
		\begin{align*}
			\| B^{-1/2}f\|_{L^{32N}}\lesssim |\xi_0|\langle t \rangle^{-\frac{2N+1}{4N}}+|\xi_0|^{2N+1}\langle |\xi_0|^{4N}t\rangle^{-\frac{2N+1}{4N}}.
		\end{align*}
	\end{thm}
   We will prove this theorem in \cref{last} and then deduce \cref{thm} from it.

  We now proceed to isolate the key resonant terms. Define
	$$
	M_1:=\{(\mu, \nu)\mid \mu+\nu = 2r+1, N+1\leq r \leq 2N \quad \omega(\mu-\nu)<-m\} ,
	$$ 
	Since $(2N-1)\omega<m<(2N+1)\omega$, we have 
	\begin{align}\label{G}
			G=\sum_{(\mu, \nu) \in M} \xi^{\mu} \bar{\xi}^{\nu} \Phi_{\mu \nu}=\bar{\xi}^{\,2N+1}\Phi_{0,2N+1}+\sum_{(\mu, \nu) \in M_1} \xi^{\mu} \bar{\xi}^{\nu} \Phi_{\mu \nu}:=\mathcal{M}_G+\mathcal{R}_G.
	\end{align}
	Let $\eta=e^{\mathrm{i}\omega t}\xi$,  by \eqref{HKG} and Duhamel's formula, we have
	\begin{align}
		f(t) &=e^{-\mathrm{i}B t}f(0)+\int_{0}^{t}e^{-\mathrm{i}B (t-s)}(-\mathrm{i}\bar{G}-\mathrm{i}\partial_{\bar{f}}\mathcal{R})ds \label{f formula}\\
		&= e^{-\mathrm{i}B t}f(0) -\mathrm{i}e^{-\mathrm{i}B t}\sum_{(\mu, \nu) \in M}\int_{0}^{t}e^{\mathrm{i} (B-\omega (\nu-\mu))s}\eta^{\nu}\bar{\eta}^{\mu}\bar{\Phi}_{\mu \nu}ds -\mathrm{i}\int_{0}^{t}e^{-\mathrm{i}B (t-s)}\partial_{\bar{f}}\mathcal{R}ds. \nonumber
	\end{align}
	Denote $\Omega=(2N+1)\omega$. Integrating by parts, we obtain the decomposition
	\begin{align}\label{f expansion}
		f(t)=\mathcal{M}_{f}+\mathcal{R}_{f},
	\end{align}
	where the leading term is given by
	\begin{align*}
		\mathcal{M}_{f}=-\xi^{2N+1}(B-\Omega-i0)^{-1}\bar{\Phi}_{0,2N+1},
	\end{align*}
	and the remainder is
	\begin{align*}
		\mathcal{R}_{f}=&e^{-\mathrm{i}B t}f(0)-\mathrm{i}\int_{0}^{t}e^{-\mathrm{i}B (t-s)}\partial_{\bar{f}}\mathcal{R}ds\\
		&+\xi_0^{2N+1}e^{-\mathrm{i}B t}(B-\Omega -\mathrm{i}0)^{-1}\bar{\Phi}_{0,2N+1} \\
		&+e^{-\mathrm{i}B t}\int_{0}^{t}e^{\mathrm{i} (B-\Omega )s}\frac{d}{ds}(\eta^{2N+1})(B-\Omega -\mathrm{i}0)^{-1}\bar{\Phi}_{0,2N+1}ds\\
		&-\mathrm{i}e^{-\mathrm{i}B t}\sum_{(\mu, \nu) \in M_1}\int_{0}^{t}e^{\mathrm{i} (B-\omega (\nu-\mu))s}\eta^{\nu}\bar{\eta}^{\mu}\bar{\Phi}_{\mu \nu}ds.
	\end{align*}
	 Substitute \eqref{f expansion} into the equation of $\xi$, we obtain 
	\begin{equation}\label{eq:xi2}
		\dot{\xi} = - \mathrm{i}\omega\xi - \mathrm{i}\partial_{\bar{\xi}}Z_0-\mathrm{i}\left\langle \partial_{\bar{\xi}}\mathcal{M}_G, \mathcal{M}_{f}\right\rangle - \mathrm{i}\left\langle \partial_{\bar{\xi} }\bar{\mathcal{M}}_G, \bar{\mathcal{M}}_{f}\right\rangle+\mathcal{R}_{\xi},
	\end{equation}
	where 
	\begin{equation}\label{eq:Rxi}
		\mathcal{R}_{\xi}=-\mathrm{i}\left\langle \partial_{\bar{\xi}}\mathcal{R}_G, \mathcal{M}_{f}\right\rangle - \mathrm{i}\left\langle \partial_{\bar{\xi} }\bar{\mathcal{R}}_G, \bar{\mathcal{M}}_{f}\right\rangle-\mathrm{i}\left\langle \partial_{\bar{\xi}}G, \mathcal{R}_{f}\right\rangle - \mathrm{i}\left\langle \partial_{\bar{\xi} }\bar{G}, \bar{\mathcal{R}}_{f}\right\rangle -\mathrm{i}\partial_{\bar{\xi}}\mathcal{R}
	\end{equation}
	are error terms. Consequently, we obtain
	\begin{align*}
		\frac{d}{dt}|\xi|^2 & =2\operatorname{Re}(\bar{\xi} \dot{\xi})\\
		&=-2(2N+1)|\xi|^{4N+2}\operatorname{Im}\langle \Phi_{0,2N+1},  (B-\Omega-i0)^{-1}\bar{\Phi}_{0,2N+1}\rangle+2\operatorname{Re}(\bar{\xi}\mathcal{R}_{\xi}),
	\end{align*}
	Note that by using Plemelji formula 
	$$\frac{1}{x \mp i 0}= \operatorname{P.V} \frac{1}{x} \pm \mathrm{i} \pi \delta(x),$$ 
	we have
	\begin{align}
		\gamma :=& (2N+1)\operatorname{Im}\langle \Phi_{0,2N+1},  (B-\Omega-i0)^{-1}\bar{\Phi}_{0,2N+1}\rangle\notag\\
		=& (2N+1)\pi\langle \Phi_{0,2N+1},  \delta(B-\Omega)\bar{\Phi}_{0,2N+1}\rangle\label{gamma}
	\end{align}
	and
	\begin{align}
		\frac{d}{dt}|\xi|^2&=-2\gamma |\xi|^{4N+2}+2\operatorname{Re}(\bar{\xi}\mathcal{R}_{\xi}).\label{eq:xi3}
	\end{align}
	The Fermi Golden Rule assumption in \cref{ass} ensures that $\gamma>0$. Formally neglecting the error terms in \eqref{eq:xi3}, we obtain
	\begin{align*}
		|\xi|\approx \frac{|\xi_0|}{(1+4N\gamma|\xi_0|^{4N}t)^{\frac{1}{4N}}}.
	\end{align*}

	Since the $L^p-L^{p'}$ dispersive decay is weaker in two dimensions than in three dimensions. The estimates for $f$ require a different argument from that used in \cite{lly1}.
	Let $\chi_1 :\bR \to [0,1]$ be a smooth bump function supported
	in $[-\frac{\Omega-m}{100},\frac{\Omega-m}{100}]$ and $\chi_1=1$ on $[-\frac{\Omega-m}{200},\frac{\Omega-m}{200}]$. Define
	\begin{align*}
		\Phi_{1}=\chi_1(B-\Omega)\Phi_{0,2N+1},\quad \Phi_{2}=\bigl(1-\chi_1(B-\Omega)\bigr)\Phi_{0,2N+1}.
	\end{align*}
	For simplicity, we denote
	\begin{align*}
		\mathcal{R}_{f,1}&=-\mathrm{i}e^{-\mathrm{i}\Omega t} \int_{0}^{t}e^{-\mathrm{i}(B-\Omega)(t-s)}\eta^{2N+1}(s)\bar{\Phi}_{1}ds,
		\\ \mathcal{R}_{f,2}&=-\mathrm{i}e^{-\mathrm{i}\Omega t} \int_{0}^{t}e^{-\mathrm{i}(B-\Omega)(t-s)}\eta^{2N+1}(s)\bar{\Phi}_{2}ds,
		\\\hat{\mathcal{R}}_f&=-\mathrm{i}\int_{0}^{t}e^{-\mathrm{i}B (t-s)}\partial_{\bar{f}}\mathcal{R}ds.
	\end{align*}
	Then, by \eqref{f formula}, we have
	\begin{align}\label{f decom}
		f(t)= e^{-\mathrm{i}B t}f(0)+\mathcal{R}_{f,1}+\mathcal{R}_{f,2}+\hat{\mathcal{R}}_f-\mathrm{i}e^{-\mathrm{i}B t}\sum_{(\mu, \nu) \in M_1}\int_{0}^{t}e^{\mathrm{i} (B-\omega (\nu-\mu))s}\eta^{\nu}\bar{\eta}^{\mu}\bar{\Phi}_{\mu \nu}ds.
	\end{align}
	This decomposition will be used to estimate $\|B^{-1/2}f\|_{L^{32N}}$.

	\section{Estimates for the discrete mode}\label{dm}
	In this section we analyze the ODE system \eqref{eq:xi3} and derive the asymptotic behavior of discrete mode.
	\begin{prop}\label{bt1}
		Let $K>0$ be a sufficiently large constant. Assume for $T>0$ we have
		\begin{align}
			\sup_{[0,T]}\left|(1+4N\gamma|\xi_0|^{4N}t)^{\frac{1}{4N}}\frac{|\xi(t)|}{|\xi_0|}-1\right|<\frac{1}{2},\label{bt11}
		\end{align}
		and 
		\begin{align}\label{rxi}
			|\mathcal{R}_{\xi}|\leq 2K|\xi_0|^2\langle t\rangle^{-\frac{4N+1+\delta}{4N}} +2K|\xi_0|^{2N+\delta}\langle |\xi_0|^{4N}t\rangle^{-\frac{2N+\delta}{4N}}\langle t\rangle^{-\frac{2N+1}{4N}}+2K|\xi_0|^{4N+1+\delta}\langle |\xi_0|^{4N}t\rangle^{-\frac{4N+1+\delta}{4N}}
		\end{align}
		for any $t\in[0,T]$, Then, there exists $\varepsilon_1>0$ such that for $|\xi_0|\leq\varepsilon_1$ we have
		\begin{align}
			\sup_{[0,T]}\left|(1+4N\gamma|\xi_0|^{4N}t)^{\frac{1}{4N}}\frac{|\xi(t)|}{|\xi_0|}-1\right|<\frac{1}{4}.\label{bt12}
		\end{align}
	\end{prop}
	
	To prove \cref{bt1}, we need the following result, which was established in \cite[Theorem 5.1]{lly1}.
	\begin{lem}\label{ode}
		Suppose that $\gamma >0$ and the error term $\mathcal{R}_{\xi}$ satisfies $$
		|\mathcal{R}_{\xi}(t)|\le Q_0 (1+4N\gamma|\xi_0|^{4N} t) ^{-\frac{4N+1}{4N}-\delta}$$
		for some small constant $Q_0$ and $\delta >0$, then
		\begin{equation}
			|\xi(t)|^{4N}\le (1+4N\gamma|\xi_0|^{4N} t)^{-1}\left(|\xi_0|^{4N}+\frac{C(\gamma^{-1/2}Q_0^{1/2}|\xi_0|^{\frac{4N-1}{2}}+\gamma^{-\frac{4N}{4N+1}}Q_0^{\frac{4N}{4N+1}})}{(1+4N\gamma|\xi_0|^{4N} t)^{\delta/2}}\right)
		\end{equation}
		for some absolute constant $C$.
		In addition, if $Q_0=O(|\xi_0|^{4N+1+\epsilon})$ and $|\xi_0|$ is sufficiently small, then
		\begin{equation}
			|\xi(t)|^{4N}\ge (1+4N\gamma|\xi_0|^{4N} t)^{-1}\left(|\xi_0|^{4N}-\frac{|\xi_0|^{4N+\epsilon}}{(1+4N\gamma|\xi_0|^{4N} t)^{\delta}}\right).	
		\end{equation}
	\end{lem}
	\medskip
	\begin{proof}[Proof of \cref{bt1}]
		Combining \eqref{eq:xi3} and assumptions \eqref{rxi}, \eqref{bt11}, we obtain
		\begin{align*}
			||\xi(t)|^2-|\xi_0|^2|\lesssim |\xi_0|^3+|\xi_0|^{4N+2} t+|\xi_0|^{2N+\delta}\langle t\rangle^{\frac{2N-1}{4N}}.
		\end{align*}
		By choosing $|\xi_0|$ to be sufficiently small, we get both \eqref{bt12} and
		\begin{align*}
			\frac{99}{100}|\xi_0|\leq|\xi(t)|\leq\frac{101}{100}|\xi_0|,
		\end{align*}
		hold for $t\in[0, |\xi_0|^{-4N(1-\delta_0)}]$, where $\delta_0<\frac{\delta}{4N+2}$. For $t\in[|\xi_0|^{-4N(1-\delta_0)} , T]$, assumption \eqref{rxi} reduces to
		\begin{align*}
			|\mathcal{R}_{\xi}|\lesssim |\xi_0|^{4N+1+\frac{\delta}{2}}\langle |\xi_0|^{4N}t\rangle^{-\frac{4N+1+\frac{\delta}{2}}{4N}}.
		\end{align*}
		Applying \cref{ode} with $t_0=|\xi_0|^{-4N(1-\delta_0)}$, we have
		\begin{align*}
			|\xi(t)|^{4N}\leq& \left(1-4\left(\frac{101}{100}\right)^{4N}N\gamma|\xi_0|^{4N\delta_0}+4\left(\frac{99}{100}\right)^{4N}N\gamma|\xi_0|^{4N} t\right)^{-1}
			\\ &\quad\times\left(\left(\frac{101}{100}\right)^{4N}|\xi_0|^{4N}+\frac{C|\xi_0|^{4N+\frac{2N\delta}{4N+1}}}{(1+4\left(\frac{99}{100}\right)^{4N}N\gamma|\xi_0|^{4N} t)^{\frac{\delta}{16N}}}\right),
		\end{align*}
		which implies that
		\begin{align*}
			|\xi(t)|<\frac{5|\xi_0|}{4(1+4N\gamma|\xi_0|^{4N}t)^{\frac{1}{4N}}}.
		\end{align*}
		
		The proof of the lower bound for $|\xi|$ is similar to the previous argument by applying \cref{ode}. We omit the details.
	\end{proof}

	\section{Estimates for the continuous mode}\label{cm}
	The goal of this section is to derive estimates of error term $\mathcal{R}_{\xi}$ from \eqref{rxi}. To this end,
	we establish   $L^{32N}$ estimates and weighted $L^4$ estimates for the continuous mode. We formulate
	the following bootstrap proposition of continuous mode $f$.
	\begin{prop}\label{conm}
		Let $K>0$ be a sufficiently large constant and $T>0$. Assume that the following a priori bounds hold:
		\begin{align}\label{bt2}
			\sup_{[0,T]}\left|(1+4N\gamma|\xi_0|^{4N}t)^{\frac{1}{4N}}\frac{|\xi(t)|}{|\xi_0|}-1\right|<\frac{1}{2},
		\end{align}
		and
		\begin{equation}\label{bt}
	\begin{aligned}
		&\| B^{-1/2}f\|_{L^{32N}}\leq 2K|\xi_0|\langle t \rangle^{-\frac{2N+1}{4N}}+2K|\xi_0|^{2N+1}\langle |\xi_0|^{4N}t\rangle^{-\frac{2N+1}{4N}},
		\\ &\| \langle x\rangle ^{-\sigma}B^{1/2}f\|_{L^{4}}\leq 2K|\xi_0|\langle t \rangle^{-\frac{1}{2}+\frac{1}{8N}}+2K|\xi_0|^{2N+\frac{5}{6}}\langle |\xi_0|^{4N}t\rangle^{-\frac{1}{2}+\frac{1}{8N}},
		\\ &|\mathcal{R}_{\xi}|\leq 2K|\xi_0|^2\langle t\rangle^{-\frac{4N+1+\delta}{4N}}+2K|\xi_0|^{2N+\delta}\langle |\xi_0|^{4N}t\rangle^{-\frac{2N+\delta}{4N}}\langle t\rangle^{-\frac{2N+1}{4N}}+2K|\xi_0|^{4N+1+\delta}\langle |\xi_0|^{4N}t\rangle^{-\frac{4N+1+\delta}{4N}},
	\end{aligned}
    \end{equation}
	for any $t\in[0,T]$ . Then, there exists $\varepsilon_2>0$ such that if $|\xi_0|\leq\varepsilon_2$, we have the improved bounds for all $t\in[0,T]$
	\begin{equation}
	\begin{aligned}
		&\| B^{-1/2}f\|_{L^{32N}}\leq K|\xi_0|\langle t \rangle^{-\frac{2N+1}{4N}}+K|\xi_0|^{2N+1}\langle |\xi_0|^{4N}t\rangle^{-\frac{2N+1}{4N}},
		\\ &\| \langle x\rangle ^{-\sigma}B^{1/2}f\|_{L^{4}}\leq K|\xi_0|\langle t \rangle^{-\frac{1}{2}+\frac{1}{8N}}+K|\xi_0|^{2N+\frac{5}{6}}\langle |\xi_0|^{4N}t\rangle^{-\frac{1}{2}+\frac{1}{8N}},
		\\ &|\mathcal{R}_{\xi}|\leq K|\xi_0|^2\langle t\rangle^{-\frac{4N+1+\delta}{4N}}+K|\xi_0|^{2N+\delta}\langle |\xi_0|^{4N}t\rangle^{-\frac{2N+\delta}{4N}}\langle t\rangle^{-\frac{2N+1}{4N}}+K|\xi_0|^{4N+1+\delta}\langle |\xi_0|^{4N}t\rangle^{-\frac{4N+1+\delta}{4N}}.
	\end{aligned}
    \end{equation}
	\end{prop}
	
	We begin by estimating $\hat{\mathcal{R}}_f$. We first establish estimates of $\partial_{\bar{f}}\mathcal{R}$.
	\begin{lem}\label{r1}
	The following estimates hold:
	\begin{align*}
		    \|B^{-1/2}\partial_{\bar{f}}\mathcal{R}_{1}\|_{W^{2,\frac{32N}{32N-1}}}&\lesssim |\xi_0|^{4N+3}\langle |\xi_0|^{4N}t \rangle^{-\frac{4N+3}{4N}},  \\
			\|B^{-1/2}\partial_{\bar{f}}\mathcal{R}_{2}\|_{W^{2,\frac{32N}{32N-1}}}&\lesssim |\xi_0|^2\langle |\xi_0|^{4N}t \rangle^{-\frac{2}{4N}}\Big(\|B^{-1/2}f\|_{L^{32N}}+\|\langle x \rangle^{-\sigma}B^{1/2}f\|_{L^4}\Big) ,\\
			\|B^{-1/2}\partial_{\bar{f}}\mathcal{R}_{3}\|_{W^{2,\frac{32N}{32N-1}}}&\lesssim |\xi_0|\langle |\xi_0|^{4N}t \rangle^{-\frac{1}{4N}} \|B^{-1/2}f\|_{L^{32N}}\Big(\|B^{-1/2}f\|_{L^{32N}}+\|\langle x \rangle^{-\sigma}B^{1/2}f\|_{L^4}\Big),\\
			\|B^{-1/2}\partial_{\bar{f}}\mathcal{R}_{4}\|_{W^{2,\frac{32N}{32N-1}}}&\lesssim  \|B^{1/2}f\|_{L^2}^{\frac{32N-4}{16N-1}}\|B^{-1/2}f\|_{L^{32N}}^{\frac{16N+1}{16N-1}},\\
			\|B^{-1/2}\partial_{\bar{f}}\mathcal{R}_{5}\|_{W^{2,\frac{32N}{32N-1}}}&\lesssim |\xi_0|^{M^\star}\langle |\xi_0|^{4N}t \rangle^{-\frac{M^\star}{4N}} .
	\end{align*}
	\end{lem}
	\begin{proof}
		The estimates for all terms except $\mathcal{R}_4$ were established in \cite[Lemma 6.1]{lly1}. For $\mathcal{R}_4$, we have
		\begin{align*}
			&\left\|B^{-1}\left(\left(B^{-1/2}f+B^{-1/2}\bar{f}\right)^3\right)\right\|_{W^{2,\frac{32N}{32N-1}}}\\ &\quad\lesssim
			\left\|\left(B^{-1/2}f\right)^3\right\|_{W^{1,\frac{32N}{32N-1}}}\\ &\quad\lesssim\|B^{1/2}f\|_{L^2}\|B^{-1/2}f\|_{L^{\frac{64N}{16N-1}}}^2
			\\ &\quad\lesssim\|B^{1/2}f\|_{L^2}^{\frac{32N-4}{16N-1}}\|B^{-1/2}f\|_{L^{32N}}^{\frac{16N+1}{16N-1}}.
		\end{align*}
	\end{proof}
	Substituting \eqref{bt2} and \eqref{bt} into \cref{r1}, we have the following corollary.

	\begin{cor}\label{r11}
		Asssuming \eqref{bt2} and \eqref{bt}, it holds that
	\begin{align*}
		    \|B^{-1/2}\partial_{\bar{f}}\mathcal{R}_{1}\|_{W^{2,\frac{32N}{32N-1}}}&\lesssim_K |\xi_0|^{4N+3}\langle |\xi_0|^{4N}t \rangle^{-\frac{4N+3}{4N}},  \\
		    \|B^{-1/2}\partial_{\bar{f}}\mathcal{R}_{2}\|_{W^{2,\frac{32N}{32N-1}}}&\lesssim_K |\xi_0|^{\frac{3}{2}}\langle |\xi_0|^{4N}t \rangle^{-\frac{1}{8N}}\langle t \rangle^{-\frac{2N+1}{4N}}+|\xi_0|^{2N+\frac{17}{6}}\langle |\xi_0|^{4N}t \rangle^{-\frac{2N+1}{4N}-\frac{1}{8N}} ,\\
			\|B^{-1/2}\partial_{\bar{f}}\mathcal{R}_{3}\|_{W^{2,\frac{32N}{32N-1}}}&\lesssim_K |\xi_0|^3\langle |\xi_0|^{4N}t \rangle^{-\frac{1}{4N}}\langle t \rangle^{-\frac{2N+1}{4N}}+|\xi_0|^{2N+3}\langle |\xi_0|^{4N}t \rangle^{-\frac{2N+2}{4N}},\\
			\|B^{-1/2}\partial_{\bar{f}}\mathcal{R}_{4}\|_{W^{2,\frac{32N}{32N-1}}}&\lesssim_K  |\xi_0|^3\langle t \rangle^{-\frac{2N+1}{4N}-\frac{1}{16N}-\frac{\delta}{N}}+|\xi_0|^{2N+3}\langle |\xi_0|^{4N}t \rangle^{-\frac{2N+1}{4N}-\frac{1}{16N}-\frac{\delta}{N}},\\
			\|B^{-1/2}\partial_{\bar{f}}\mathcal{R}_{5}\|_{W^{2,\frac{32N}{32N-1}}}&\lesssim_K |\xi_0|^{M^\star}\langle |\xi_0|^{4N}t \rangle^{-\frac{M^\star}{4N}} .
	\end{align*}
	\end{cor}	

	The following lemma can be proved similarly.
	\begin{lem}\label{est:partial f of R 2} Let $\sigma> 3$, the following estimates hold:
		\begin{align*}
			&\|\langle x \rangle^{\sigma}B^{1/2}\partial_{\bar{f}}\mathcal{R}_{1}\|_{W^{1,4/3}}\lesssim_K |\xi_0|^{4N+3}\langle |\xi_0|^{4N}t \rangle^{-\frac{4N+3}{4N}}  ,\\
			&\|\langle x \rangle^{\sigma}B^{1/2}\partial_{\bar{f}}\mathcal{R}_{2}\|_{W^{1,4/3}}\lesssim_K|\xi_0|^2\langle |\xi_0|^{4N}t \rangle^{-\frac{2}{4N}}\Big(\|B^{-1/2}f\|_{L^{32N}}+\|\langle x \rangle^{-\sigma}B^{1/2}f\|_{L^4}\Big) ,\\
			&\|\langle x \rangle^{\sigma}B^{1/2}\partial_{\bar{f}}\mathcal{R}_{3}\|_{W^{1,4/3}}\lesssim_K |\xi_0|\langle |\xi_0|^{4N}t \rangle^{-\frac{1}{4N}} \|B^{-1/2}f\|_{L^{32N}}\Big(\|B^{-1/2}f\|_{L^{32N}}+\|\langle x \rangle^{-\sigma}B^{1/2}f\|_{L^4}\Big),\\
			&\|B^{1/2}\partial_{\bar{f}}\mathcal{R}_{4}\|_{W^{1,4/3}}\lesssim_K \|B^{1/2}f\|_{L^2}^{\frac{24N-3}{16N-1}}\|B^{-1/2}f\|_{L^{32N}}^{\frac{24N}{16N-1}},\\
			&\|\langle x \rangle^{\sigma}B^{1/2}\partial_{\bar{f}}\mathcal{R}_{5}\|_{W^{1,4/3}}\lesssim_K|\xi_0|^{M^\star}\langle |\xi_0|^{4N}t \rangle^{-\frac{M^\star}{4N}} .
		\end{align*}
	\end{lem}
	\begin{cor}\label{r12}
			Asssuming \eqref{bt2} and \eqref{bt}, it holds that
	    \begin{align*}
		    &\|\langle x \rangle^{\sigma}B^{1/2}\partial_{\bar{f}}\mathcal{R}_{1}\|_{W^{1,4/3}}\lesssim_K |\xi_0|^{4N+3}\langle |\xi_0|^{4N}t \rangle^{-\frac{4N+3}{4N}},  \\
		    &\|\langle x \rangle^{\sigma}B^{1/2}\partial_{\bar{f}}\mathcal{R}_{2}\|_{W^{1,4/3}}\lesssim_K |\xi_0|^{\frac{5}{2}}\langle t \rangle^{-\frac{1}{2}}+|\xi_0|^{2N+\frac{17}{6}}\langle |\xi_0|^{4N}t \rangle^{-\frac{2N+1}{4N}} ,\\
			&\|\langle x \rangle^{\sigma}B^{1/2}\partial_{\bar{f}}\mathcal{R}_{3}\|_{W^{1,4/3}}\lesssim_K |\xi_0|^3\langle |\xi_0|^{4N}t \rangle^{-\frac{1}{4N}}\langle t \rangle^{-\frac{2N+1}{4N}}+|\xi_0|^{2N+3}\langle |\xi_0|^{4N}t \rangle^{-\frac{2N+2}{4N}},\\
			&\|B^{1/2}\partial_{\bar{f}}\mathcal{R}_{4}\|_{W^{1,4/3}}\lesssim_K  |\xi_0|^3\langle t \rangle^{-\frac{12N+6}{16N-1}}+|\xi_0|^{3N+\frac{3N}{16N-1}+3}\langle |\xi_0|^{4N}t \rangle^{-\frac{12N+6}{16N-1}},\\
			&\|\langle x \rangle^{\sigma}B^{1/2}\partial_{\bar{f}}\mathcal{R}_{5}\|_{W^{1,4/3}}\lesssim_K |\xi_0|^{M^\star}\langle |\xi_0|^{4N}t \rangle^{-\frac{M^\star}{4N}} .
	    \end{align*}
	\end{cor}
	
	Using \cref{r11,r12} , we obtain the following proposition.
	\begin{prop}\label{rf}
		Under the assumptions \eqref{bt2} and \eqref{bt}, the following estimates hold for $\sigma>3$,:
		\begin{align*}
			&\|B^{-1/2}\hat{\mathcal{R}}_f\|_{L^{32N}}\lesssim_K |\xi_0|^{\frac{5}{4}}\langle |\xi_0|^{4N}t \rangle^{-\frac{\delta}{N}}\langle t \rangle^{-\frac{2N+1}{4N}}+|\xi_0|^{2N+2}\langle |\xi_0|^{4N}t \rangle^{-\frac{2N+1}{4N}-\frac{\delta}{N}},\\
			&\|\langle x \rangle^{-\sigma}B^{1/2}\hat{\mathcal{R}}_f\|_{L^4} \lesssim_K |\xi_0|^{\frac{5}{2}}\langle t \rangle ^{-\frac{1}{2}+\frac{1}{8N}}+|\xi_0|^{2N+\frac{7}{6}}\langle |\xi_0|^{4N}t \rangle^{-\frac{1}{2}+\frac{1}{8N}}
		\end{align*}		
	\end{prop}
	\begin{proof}
		By \cref{Lp-Lp',con,r11}, we have
		\begin{align*}
			\|B^{-1/2}\hat{\mathcal{R}}_f\|_{L^{32N}}&\lesssim_K \int_{0}^{t}\langle t-s\rangle^{-1+\frac{1}{16N}}\|B^{-1/2}\partial_{\bar{f}}\mathcal{R}\|_{W^{2,\frac{32N}{32N-1}}}ds\\
			&\lesssim_K\int_{0}^{t}\langle t-s\rangle^{-1+\frac{1}{16N}}\biggl(|\xi_0|^\frac{3}{2}\langle |\xi_0|^{4N}s \rangle^{-\frac{1}{8N}}\langle s \rangle^{-\frac{2N+1}{4N}}
			\\ &\qquad\qquad+|\xi_0|^3\langle s \rangle^{-\frac{2N+1}{4N}-\frac{1}{16N}-\frac{\delta}{N}}+|\xi_0|^{2N+\frac{17}{6}}\langle |\xi_0|^{4N}s \rangle^{-\frac{2N+1}{4N}-\frac{1}{16N}-\frac{\delta}{N}}\biggr)ds
			\\ & \lesssim_K |\xi_0|^{\frac{5}{4}}\langle |\xi_0|^{4N}t \rangle^{- \frac{1}{16N}}\langle t \rangle^{-\frac{2N+1}{4N}}
			+|\xi_0|^3\langle t \rangle^{-\frac{2N+1}{4N}-\frac{\delta}{N}}+|\xi_0|^{2N+2}\langle |\xi_0|^{4N}t \rangle^{-\frac{2N+1}{4N}-\frac{\delta}{N}}
			\\ &\lesssim_K|\xi_0|^{\frac{5}{4}}\langle |\xi_0|^{4N}t \rangle^{-\frac{\delta}{N}}\langle t \rangle^{-\frac{2N+1}{4N}}+|\xi_0|^{2N+2}\langle |\xi_0|^{4N}t \rangle^{-\frac{2N+1}{4N}-\frac{\delta}{N}}.
		\end{align*}
		
		Similarly, by \cref{Weighted-Lp,con,r12}, we have
		\begin{align*}
			\|\langle x \rangle^{-\sigma}B^{1/2}\hat{\mathcal{R}}_f\|_{L^4}&\lesssim_K \int_{0}^{t}\langle t-s\rangle^{-1 }\sum_{d\in\{1,2,3,5\}}\|\langle x \rangle^{\sigma}B^{1/2}\partial_{\bar{f}}\mathcal{R}_{d}\|_{W^{1,4/3}}ds
			\\ &\qquad +\int_{0}^{t}\langle t-s\rangle^{-\frac{1}{2}}\|B^{1/2}\partial_{\bar{f}}\mathcal{R}_{4}\|_{W^{1,4/3}}ds
			\\ &\lesssim_K \int_{0}^{t}\langle t-s\rangle^{-1 }\left(|\xi_0|^{\frac{5}{2}}\langle s \rangle^{-\frac{1}{2}}+|\xi_0|^{2N+\frac{17}{6}}\langle |\xi_0|^{4N}s \rangle^{-\frac{2N+1}{4N}}\right)ds
			\\ &\qquad +\int_{0}^{t}\langle t-s\rangle^{-\frac{1}{2}}\left(|\xi_0|^3\langle s \rangle^{-\frac{12N+6}{16N-1}}+|\xi_0|^{3N+\frac{3N}{16N-1}+3}\langle |\xi_0|^{4N}s \rangle^{-\frac{12N+6}{16N-1}}\right)ds
			\\ &\lesssim_K |\xi_0|^{\frac{5}{2}}\langle t\rangle^{-\frac{1}{2}+\frac{1}{8N}}+|\xi_0|^{2N+2}\langle|\xi_0|^{4N}t\rangle^{-\frac{1}{2}+\frac{1}{8N}}	
			\\ &\qquad+|\xi_0|^3\langle t\rangle^{-\frac{8N+13}{32N-2}}+|\xi_0|^{N+\frac{3N}{16N-1}+3}\langle|\xi_0|^{4N}t\rangle^{-\frac{8N+13}{32N-2}}.
		\end{align*}
		For $N=1,2$, we have
		\begin{align*}
			\frac{8N+13}{32N-2}>\frac{1}{2}-\frac{1}{8N},\qquad N+\frac{3N}{16N-1}+3>2N+\frac{7}{6}.
		\end{align*}
		Thus, we obtain
		\begin{align*}
			\|\langle x \rangle^{-\sigma}B^{1/2}\hat{\mathcal{R}}_f\|_{L^4}\lesssim_K|\xi_0|^{\frac{5}{2}}\langle t \rangle ^{-\frac{1}{2}+\frac{1}{8N}}+|\xi_0|^{2N+\frac{7}{6}}\langle |\xi_0|^{4N}t \rangle^{-\frac{1}{2}+\frac{1}{8N}}.
		\end{align*}
	\end{proof}
	
	To establish the improved bound for $\mathcal{R}_{\xi}$, we also need the estimates of $\partial_{\bar{\xi}}\mathcal{R}$.
	\begin{lem}
		Suppose the bootstrap assumptions \eqref{bt2}, \eqref{bt} are in place. Then we have
		\begin{align*}
			|\partial_{\bar{\xi}}\mathcal{R}|\lesssim_K |\xi_0|^3\langle t \rangle^{-\frac{4N+2}{4N}}+|\xi_0|^{4N+3}\langle |\xi_0|^{4N}t \rangle^{-\frac{4N+3}{4N}}.
		\end{align*}
	\end{lem}
	\begin{proof}
		The proof is similar to the proof of Lemma 6.7 in \cite{lly1}. We omit the details.
	\end{proof}

	We are able to prove the improved bound of $\mathcal{R_\xi}$.
	\begin{prop}\label{rxie}
		Suppose the bootstrap assumptions \eqref{bt2}, \eqref{bt} are in place. Then we have
		\begin{align*}
			|\mathcal{R}_{\xi}|&\leq K_1\bigl(|\xi_0|^3\langle t \rangle^{-\frac{4N+1+\delta}{4N}}+|\xi_0|^{2N+1}\langle |\xi_0|^{4N}t\rangle^{-\frac{2N+\delta}{4N}}\langle t\rangle^{-\frac{2N+1}{4N}}+|\xi_0|^{4N+\frac{3}{2}}\langle |\xi_0|^{4N}t\rangle^{-\frac{4N+1+\delta}{4N}}\bigr).
		\end{align*}
		where $K_1=K_1(K)$ is a constant whose size depends on the size of the constant $K$ in the bootstrap assumptions \eqref{bt}.
	\end{prop}
	\begin{proof}
		Using formula \eqref{eq:Rxi} of $\mathcal{R}_{\xi}$, we have
		\begin{align*}
			|\mathcal{R}_{\xi}|&\lesssim|\xi|^{4N+3}+|\xi|^{2N}\|\langle x\rangle^{-\sigma}B^{-1/2}\mathcal{R}_f\|_{L^2}+|\partial_{\bar{\xi}}\mathcal{R}|
			\\ &\lesssim_K |\xi_0|^3\langle t \rangle^{-\frac{4N+1+\delta}{4N}}+|\xi_0|^{4N+2+\delta}\langle |\xi_0|^{4N}t\rangle^{-\frac{4N+1+\delta}{4N}}+|\xi_0|^{2N}\langle |\xi_0|^{4N}t\rangle^{-\frac{2N}{4N}}\|\langle x\rangle^{-\sigma}B^{-1/2}\mathcal{R}_f\|_{L^2}
		\end{align*}
		It remains to estimate $\|\langle x\rangle^{-\sigma}B^{-1/2}\mathcal{R}_f\|_{L^2}$. Since
		\begin{align*}
			\mathcal{R}_f&=e^{-\mathrm{i}B t}f(0) +\hat{\mathcal{R}}_f
			+\eta^{2N+1}(0)e^{-\mathrm{i}Bt}(B-\Omega-i0)^{-1}\bar{\Phi}_{0,2N+1}
		\\ &\quad+e^{-\mathrm{i}\Omega t}\int_{0}^{t}e^{-\mathrm{i} (B-\Omega )(t-s)}\frac{d}{ds}(\eta^{2N+1})(B-\Omega -\mathrm{i}0)^{-1}\bar{\Phi}_{0,2N+1}ds
		 \\ &\quad-\mathrm{i}e^{-\mathrm{i}B t}\sum_{(\mu, \nu) \in M_1}\int_{0}^{t}e^{\mathrm{i} (B-\omega (\nu-\mu))s}\eta^{\nu}\bar{\eta}^{\mu}\bar{\Phi}_{\mu \nu}ds, 
		\end{align*}
		we have
		\begin{align*}
			\|\langle x\rangle^{-\sigma}B^{-1/2}\mathcal{R}_f\|_{L^2}\|&\lesssim \|B^{-1/2}e^{-\mathrm{i}B t}f(0)\|_{L^{32N}}+\|B^{-1/2}\hat{\mathcal{R}}_f\|_{L^{32N}}
			\\ &\quad+|\xi_0|^{2N+1}\|\langle x\rangle^{-\sigma}e^{-\mathrm{i}Bt}(B-\Omega-i0)^{-1}\bar{\Phi}_{0,2N+1}\|_{L^2}
			\\ &\quad+\int_{0}^{t}\|\langle x\rangle^{-\sigma}e^{-\mathrm{i} B(t-s)}(B-\Omega -\mathrm{i}0)^{-1}B^{-1/2}\bar{\Phi}_{0,2N+1}\|_{L^2}\bigl|\frac{d}{ds}(\eta^{2N+1})\bigr|ds
			\\ &\quad +\sum_{(\mu, \nu) \in M_1}\int_{0}^{t}\|\langle x\rangle^{-\sigma}e^{-\mathrm{i} B(t-s)}B^{-1/2}\bar{\Phi}_{\mu \nu}\|_{L^2}\bigl|\eta^{\nu}\bar{\eta}^{\mu}\bigr|ds.
		\end{align*}
		Applying \cref{Lp-Lp',lem-singular-resolvents,rf}, we obtain
		\begin{align*}
			\|\langle x\rangle^{-\sigma}B^{-1/2}\mathcal{R}_f\|_{L^2}\lesssim_K |\xi_0|\langle t\rangle^{-1+\frac{1}{16N}}+|\xi_0|^{\frac{5}{4}}\langle |\xi_0|^{4N}t \rangle^{-\frac{\delta}{N}}\langle t \rangle^{-\frac{2N+1}{4N}}+|\xi_0|^{2N+\frac{3}{2}}\langle |\xi_0|^{4N}t \rangle^{-\frac{2N+1+\delta}{4N}}.
		\end{align*}
		Thus,
		\begin{align*}
			|\mathcal{R}_{\xi}|&\leq K_1\bigl(|\xi_0|^3\langle t \rangle^{-\frac{4N+1+\delta}{4N}}+|\xi_0|^{2N+1}\langle |\xi_0|^{4N}t\rangle^{-\frac{2N+\delta}{4N}}\langle t\rangle^{-\frac{2N+1}{4N}}+|\xi_0|^{4N+\frac{3}{2}}\langle |\xi_0|^{4N}t\rangle^{-\frac{4N+1+\delta}{4N}}\bigr).
		\end{align*}

	\end{proof}

	 We now prove the improved weighted $L^4$ estimates. Since weighted norm decays faster, we can use the decomposition of $f$ in \eqref{f formula} instead of the more complicated decomposition
	in \eqref{f expansion}.
	\begin{prop}\label{l4}
		Suppose the bootstrap assumptions \eqref{bt2}, \eqref{bt} are in place. Then we have
		\begin{align*}
			\| \langle x\rangle ^{-\sigma}B^{1/2}f\|_{L^{4}}&\leq C\left(|\xi_0|\langle t\rangle^{-\frac{1}{2}}+|\xi_0|^{2N+\frac{5}{6}}\langle |\xi_0|^{4N}t\rangle^{-\frac{1}{2}+\frac{1}{8N}}\right)
			\\ &\quad+K_1\left(|\xi_0|^{\frac{5}{2}}\langle t \rangle ^{-\frac{1}{2}+\frac{1}{8N}}+|\xi_0|^{2N+\frac{7}{6}}\langle |\xi_0|^{4N}t \rangle^{-\frac{1}{2}+\frac{1}{8N}}\right),
		\end{align*}
		where $C\geq 1$ is some absolute constant and $K_1=K_1(K)$ is a constant whose size depends on the size of the constant $K$ in the bootstrap assumptions \eqref{bt}.
	\end{prop}
	\begin{proof}
		Recall that
		\begin{align*}
			f(t) &=e^{-\mathrm{i}B t}f(0)+\int_{0}^{t}e^{-\mathrm{i}B (t-s)}(-\mathrm{i}\bar{G}-\mathrm{i}\partial_{\bar{f}}\mathcal{R})ds.
		\end{align*}
		By \cref{Lp-Lp',Weighted-Lp,rf}, we have
		\begin{align*}
			\| \langle x\rangle ^{-\sigma}B^{1/2}f\|_{L^{4}}&\leq C \left(\|e^{-\mathrm{i}B t}B^{1/2}f(0)\|_{L^4}+\| \langle x\rangle ^{-\sigma}B^{1/2}\int_{0}^{t}e^{-\mathrm{i}B (t-s)}\bar{G}ds\|_{L^{4}}+\|\langle x \rangle^{-\sigma}B^{1/2}\hat{\mathcal{R}}_f\|_{L^4}\right)
			\\ &\leq C\left(\langle t \rangle^{-\frac{1}{2}}\|B^{1/2}f(0)\|_{W^{1,\frac{4}{3}}}+|\xi_0|^{2N+1}\int_{0}^{t}\langle t-s\rangle^{-1}\langle |\xi_0|^{4N}s \rangle^{-\frac{2N+1}{4N}}ds\right)
			\\ &\quad +K_1\left(|\xi_0|^{\frac{5}{2}}\langle t \rangle ^{-\frac{1}{2}+\frac{1}{8N}}+|\xi_0|^{2N+\frac{7}{6}}\langle |\xi_0|^{4N}t \rangle^{-\frac{1}{2}+\frac{1}{8N}}\right)
			\\ &\leq C\left(|\xi_0|\langle t\rangle^{-\frac{1}{2}}+|\xi_0|^{2N+\frac{5}{6}}\langle |\xi_0|^{4N}t\rangle^{-\frac{1}{2}+\frac{1}{8N}}\right)
			\\ &\quad+K_1\left(|\xi_0|^{\frac{5}{2}}\langle t \rangle ^{-\frac{1}{2}+\frac{1}{8N}}+|\xi_0|^{2N+\frac{7}{6}}\langle |\xi_0|^{4N}t \rangle^{-\frac{1}{2}+\frac{1}{8N}}\right).
		\end{align*}
	\end{proof}
	We now turn to proving the improved $L^{32N}$ estimates. We first prove the following lemma for the free Klein-Gordon equation.
	
	\begin{lem}\label{osc-flat}
		Suppose the bootstrap assumptions \eqref{bt2}, \eqref{bt} are in place. Let $B_0=\sqrt{-\Delta+m^2}$ and $g\in \mathcal{S}(\bR^2)$. Set
		\begin{align*}
			g_1=\chi_1(B_0-\Omega)g,
		\end{align*}
		and
		\begin{align*}
			I(t,x)= \int_{0}^{t}e^{-\mathrm{i}(B_0-\Omega)(t-s)}\eta^{2N+1}(s)g_1ds.
		\end{align*}
		Then
		\begin{align*}
			\|I\|_{L^{32N}}\leq C|\xi_0|^{2N+1}\langle|\xi_0|^{4N}t \rangle^{-\frac{2N+1}{4N}}+K_1|\xi_0|^{2N+2}\langle|\xi_0|^{4N}t\rangle^{-\frac{2N+1}{4N}},
		\end{align*}
		where $C$ is an absolute constant and $K_1=K_1(K)$ depends on the constant $K$ in the bootstrap assumption \eqref{bt}.
	\end{lem}
	\begin{proof}
		We decompose $I$ as
		\begin{align*}
			I &=\left( \int_{0}^{t^{1-\frac{1}{4N}}}+\int_{t^{1-\frac{1}{4N}}}^{\frac{t}{2}}+\int_{\frac{t}{2}}^{t}\right)e^{-\mathrm{i}(B_0-\Omega)(t-s)}\eta^{2N+1}(s)g_1ds
			\\ & :=I_1+I_2+I_3.
		\end{align*}
		The conclusion of \cref{osc-flat} follows once we establish the following estimates:
		\begin{itemize}
			\smallskip
			\item    For $I_1$, we have
			\begin{align*}
				\|I_1\|_{L^{32N}}\leq C|\xi_0|^{2N+1}\langle |\xi_0|^{4N}t \rangle^{-\frac{2N+1}{4N}}.
			\end{align*}
			
			\smallskip
			\item For $I_2$, we have
			\begin{align*}
				|I_2|&\leq C|\xi_0|^{2N+1}\langle|\xi_0|^{4N}t \rangle^{-\frac{2N+1}{4N}}\bigl(\langle r\rangle^{-\frac{2N-1}{16N^2}}\mathds{1}_{\{\frac{t}{4a_2}<r<\frac{t}{a_1}\}}(x)+(1+t+r)^{-1+\frac{2N+1}{16N^2}}\bigr)
			\\ &\quad+K_1|\xi_0|^{2N+2}\langle|\xi_0|^{4N}t\rangle^{-\frac{2N+1}{4N}}\langle r\rangle^{-\frac{2N-1}{16N^2}}\mathds{1}_{\{\frac{t}{4a_2}<r<\frac{t}{a_1}\}}(x).
			\end{align*}
			
			\smallskip
			\item For $I_3$, we have
			\begin{align*}
				|I_3|&\leq C|\xi_0|^{2N+1}\langle|\xi_0|^{4N}t \rangle^{-\frac{2N+1}{4N}}\bigl(\langle r\rangle^{-\frac{1}{4N}}\mathds{1}_{\{r<\frac{t}{2a_1}\}}(x)+(1+t+r)^{-1}\bigr)
			\\ &\quad+K_1|\xi_0|^{2N+2}\langle|\xi_0|^{4N}t\rangle^{-\frac{2N+1}{4N}}\langle r\rangle^{-\frac{1}{4N}}\mathds{1}_{\{r<\frac{t}{2a_1}\}}(x).
			\end{align*}
		\end{itemize}

		\medskip
        \noindent\emph{Estimate of $I_1$.}
		Applying \cref{Lp-Lp'} and bootstrap assumption \eqref{bt2}, we have
		\begin{align*}
			\|I_1\|_{L^{32N}} &\lesssim \int_{0}^{t^{1-\frac{1}{4N}}} \langle t-s\rangle^{-1+\frac{1}{16N}}|\eta(s)|^{2N+1}ds
			\\ &\lesssim\langle t \rangle^{-1+\frac{1}{16N}}\int_{0}^{t^{1-\frac{1}{4N}}} |\eta(s)|^{2N+1}ds
			\\ &\lesssim|\xi_0|^{2N+1}\langle |\xi_0|^{4N}t \rangle^{-\frac{2N+1}{4N}}.
		\end{align*}

		\medskip
        \noindent\emph{Estimate of $I_2$.}
		Set $r=|x|$. Let $\chi_2$ be a smooth bump function supported in $(a_1,a_2)$ such that $\chi_2=1$ on $[a_1+\epsilon,a_2-\epsilon]$ where $a_1,a_2,\epsilon$ are constants in \cref{kg-asy}. Define
		\begin{align*}
			\psi_1=-\frac{2\pi  \mathrm{i}m(t-s)}{(t-s)^2-r^2}\chi_1\bigl(\frac{m(t-s)}{\sqrt{(t-s)^2-r^2}}-\Omega\bigr)\hat{g}\bigl(\frac{mx}{\sqrt{(t-s)^2-r^2}}\bigr)\chi_2\bigl(\frac{t-s}{r}\bigr),
		\end{align*}
		and
		\begin{align*}
			\phi_1=-m\sqrt{(t-s)^2-r^2}+\Omega(t-s).
		\end{align*}
		By \cref{kg-asy}, we can decompose $I_2$ into two parts:
		\begin{align*}
			I_2=I_{2,M}+I_{2,R}
		\end{align*}
		where
		\begin{align*}
			I_{2,M}=\int_{t^{1-\frac{1}{4N}}}^{\frac{t}{2}}e^{\mathrm{i}\phi_1}\psi_1\eta^{2N+1}(s)ds
		\end{align*}
		and the remainder $I_{2,R}$ satisfies
		\begin{align*}
			|I_{2,R}|\lesssim\int_{t^{1-\frac{1}{4N}}}^{\frac{t}{2}}\frac{|\eta(s)|^{2N+1}}{(1+t-s+r)^2}ds.
		\end{align*}

		We begin with the estimate of $I_{2,M}$. By the support property of $\psi_1$, we may rewrite $I_{2,M}$ as
		\begin{align*}
			I_{2,M}=\int_{J_1}e^{\mathrm{i}\phi_1}\psi_1\eta^{2N+1}(s)ds,
		\end{align*}
		where 
		\begin{align*}
			J_1=[t^{1-\frac{1}{4N}},\frac{t}{2}]\cap[t-a_2r,t-a_1r],
		\end{align*}
		and $I_{2,M}$ vanishes unless $\frac{t}{4a_2}<r<\frac{t}{a_1}$. On $J_1$, a direct computation yields
		\begin{align}\label{phi1}
			\partial^2_s\phi_1=\frac{mr^2}{\bigl((t-s)^2-r^2\bigr)^{\frac{3}{2}}}\asymp \frac{1}{r},
		\end{align}
		and
		\begin{align*}
			r|\psi_1|+r^2|\partial_s\psi_1|\lesssim 1.
		\end{align*}
		Thus, by \eqref{phi1}, $\partial_s\phi_1$ is increasing on $J_1$. Set
		\begin{align*}
			J_{1,1}=J_1\cap\{s :|\partial_s\phi_1|\leq r^{-\frac{1}{4N}}\}.
		\end{align*}
		Then
		\begin{align*}
			|J_{1,1}|\lesssim r^{1-\frac{1}{4N}}.
		\end{align*}
		We also define
		\begin{align*}
			J_{1,2}=J_1\cap\{s :|\partial_s\phi_1|\geq r^{-\frac{1}{4N}}\}.
		\end{align*}
		On $J_{1,1}$, we have
		\begin{align*}
			|\int_{J_{1,1}}e^{\mathrm{i}\phi_1}\psi_1\eta^{2N+1}(s)ds|&\lesssim r^{-\frac{1}{4N}}|\eta(t^{1-\frac{1}{4N}})|^{2N+1}\mathds{1}_{\{\frac{t}{4a_2}<r<\frac{t}{a_1}\}}(x)
			\\ &\lesssim |\xi_0|^{2N+1}\langle|\xi_0|^{4N}t \rangle^{-\frac{2N+1}{4N}}\langle t\rangle^{-\frac{2N-1}{16N^2}}\mathds{1}_{\{\frac{t}{4a_2}<r<\frac{t}{a_1}\}}(x).
		\end{align*}
		On $J_{1,2}$, integration by parts yields
		\begin{align*}
			|\int_{J_{1,2}}e^{\mathrm{i}\phi_1}\psi_1\eta^{2N+1}(s)ds| \lesssim\|\frac{\psi_1}{\partial_s\phi_1}\eta^{2N+1}\|_{L^{\infty}(J_{1,2})}+\int_{J_{1,2}}|\partial_s\bigl(\frac{\psi_1}{\partial_s\phi_1}\eta^{2N+1}\bigr)|ds.
		\end{align*}
		By equation \eqref{eq:xi2} and bootstrap assumptions \eqref{bt2}, \eqref{bt}, we have
		\begin{align*}
			|\partial_s\bigl(\frac{\psi_1}{\partial_s\phi_1}\eta^{2N+1}\bigr)|&\lesssim r^{-2+\frac{1}{2N}}|\eta(s)|^{2N+1}+r^{-1+\frac{1}{4N}}|\eta(s)|^{2N+3}+r^{-1+\frac{1}{4N}}|\eta(s)|^{2N}|\mathcal{R}_{\xi}(s)|
			\\ & \leq C|\xi_0|^{2N+1}\langle|\xi_0|^{4N}t \rangle^{-\frac{2N+1}{4N}}\langle r \rangle^{-1+\frac{6N+1}{16N^2}}\bigl(\langle r \rangle^{-1}+\langle s\rangle^{-\frac{1}{2N}}\bigr)
			\\ &\quad+K_1|\xi_0|^{2N+2}\langle|\xi_0|^{4N}t\rangle^{-\frac{2N+1}{4N}}\langle r \rangle^{-1+\frac{6N+1}{16N^2}}\langle s\rangle^{-\frac{1}{2N}}.
		\end{align*}
		It follows that
		\begin{align*}
			|\int_{J_{1,2}}e^{\mathrm{i}\phi_1}\psi_1\eta^{2N+1}(s)ds|&\leq C|\xi_0|^{2N+1}\langle|\xi_0|^{4N}t \rangle^{-\frac{2N+1}{4N}}\langle r\rangle^{-\frac{2N-1}{16N^2}}\mathds{1}_{\{\frac{t}{4a_2}<r<\frac{t}{a_1}\}}(x)
			\\ &\quad+K_1|\xi_0|^{2N+2}\langle|\xi_0|^{4N}t\rangle^{-\frac{2N+1}{4N}}\langle r\rangle^{-\frac{2N-1}{16N^2}}\mathds{1}_{\{\frac{t}{4a_2}<r<\frac{t}{a_1}\}}(x).
		\end{align*}

		For $I_{2,R}$, we have
		\begin{align*}
			|I_{2,R}|\lesssim|\xi_0|^{2N+1}\langle |\xi_0|^{4N}t \rangle^{-\frac{2N+1}{4N}}(1+t+r)^{-1+\frac{2N+1}{16N^2}}.
		\end{align*}

		\medskip
        \noindent\emph{Estimate of $I_3$.}
		As before, we decompose $I_3$ into two parts:
		\begin{align*}
			I_3=I_{3,M}+I_{3,R},
		\end{align*}
		where
		\begin{align*}
			I_{3,M}=\int_{\frac{t}{2}}^{t}e^{\mathrm{i}\phi_1}\psi_1\eta^{2N+1}(s)ds
		\end{align*}
		and the remainder $I_{3,R}$ satisfies
		\begin{align*}
			|I_{3,R}|\lesssim\int_{\frac{t}{2}}^{t}\frac{|\eta(s)|^{2N+1}}{(1+t-s+r)^2}ds.
		\end{align*}

		We first estimate $I_{3,M}$. By the support property of $\psi_1$, $I_{3,M}$ vanishes unless $r<\frac{t}{2a_1}$. Define
		\begin{align*}
			J_{2} =[t/2,t]\cap[t-a_2r,t-a_1r],
			\\ J_{2,1}=J_2\cap\{s :|\partial_s\phi_1|\leq r^{-\frac{1}{4N}}\},
			\\ J_{2,2}=J_2\cap\{s :|\partial_s\phi_1|\geq r^{-\frac{1}{4N}}\}.
		\end{align*}
		By an argument similar to that used in the proof of estimate for $I_{2,M}$, we obtain
		\begin{align*}
			|\int_{J_{2,1}}e^{\mathrm{i}\phi_1}\psi_1\eta^{2N+1}(s)ds|&\lesssim r^{-\frac{1}{4N}}|\eta\bigl(\frac{t}{2}\bigr)|^{2N+1}\mathds{1}_{\{r<\frac{t}{2a_1}\}}(x)
			\\ &\lesssim |\xi_0|^{2N+1}\langle |\xi_0|^{4N}t\rangle^{-\frac{2N+1}{4N}}r^{-\frac{1}{4N}}\mathds{1}_{\{r<\frac{t}{2a_1}\}}(x),
		\end{align*}
		and
		\begin{align*}
			|\int_{J_{2,2}}e^{\mathrm{i}\phi_1}\psi_1\eta^{2N+1}(s)ds|&\lesssim\|\frac{\psi_1}{\partial_s\phi_1}\eta^{2N+1}\|_{L^{\infty}(J_{2,2})}+\int_{J_{2,2}}|\partial_s\bigl(\frac{\psi_1}{\partial_s\phi_1}\eta^{2N+1}\bigr)|ds
			\\ &\lesssim |\xi_0|^{2N+1}\langle |\xi_0|^{4N}t\rangle^{-\frac{2N+1}{4N}}r^{-1+\frac{1}{4N}}\mathds{1}_{\{r<\frac{t}{2a_1}\}}(x)
			\\ &\quad+r^{-2+\frac{1}{2N}}\int_{J_{2,2}}|\eta(s)|^{2N+1}ds\mathds{1}_{\{r<\frac{t}{2a_1}\}}(x)
			\\ &\quad+r^{-1+\frac{1}{4N}}\int_{J_{2,2}}\bigl(|\eta(s)|^{2N+3}+|\eta(s)|^{2N}|\mathcal{R}_{\xi}(s)|\bigr)ds\mathds{1}_{\{r<\frac{t}{2a_1}\}}(x)
			\\ &\leq C|\xi_0|^{2N+1}\langle |\xi_0|^{4N}t\rangle^{-\frac{2N+1}{4N}}r^{-\frac{1}{4N}}\mathds{1}_{\{r<\frac{t}{2a_1}\}}(x)
			\\ &\quad+K_1|\xi_0|^{2N+2}\langle |\xi_0|^{4N}t\rangle^{-\frac{2N+1}{4N}}r^{-\frac{1}{4N}}\mathds{1}_{\{r<\frac{t}{2a_1}\}}(x).
		\end{align*}

		To complete the estimate of $I_3$, it remains to estimate $I_{3,R}$. For $I_{3,R}$, we have
		\begin{align*}
			|I_{3,R}|&\lesssim|\xi_0|^{2N+1}\langle |\xi_0|^{4N}t\rangle^{-\frac{2N+1}{4N}}\int_{0}^{\frac{t}{2}}\frac{ds}{(1+s+r)^2}
			\\ &\lesssim|\xi_0|^{4N}t\rangle^{-\frac{2N+1}{4N}} \langle r\rangle^{-1}.
		\end{align*}
		This completes the estimate for $I_3$.

		Integrating the pointwise bounds for $I_2$, $I_3$, we obtain the $L^{32N}$ estimates for $I$.

	\end{proof}

	Using the wave operator and the preceding lemma, we obtain the following estimates for $\mathcal{R}_{f,1}$.
	\begin{prop}\label{rf1}
		Suppose the bootstrap assumptions \eqref{bt2}, \eqref{bt} are in place. Then
		\begin{align*}
			\|B^{-1/2}\mathcal{R}_{f,1}\|_{L^{32N}} \leq C|\xi_0|^{2N+1}\langle|\xi_0|^{4N}t \rangle^{-\frac{2N+1}{4N}}+K_1|\xi_0|^{2N+2}\langle|\xi_0|^{4N}t\rangle^{-\frac{2N+1}{4N}},
		\end{align*}
		where $C$ is an absolute constant and $K_1=K_1(K)$ depends on the constant $K$ in the bootstrap assumption \eqref{bt}.
	\end{prop}
	\begin{proof}
	By \cref{wpe}, we have
	\begin{align*}
		B^{-1/2}\mathcal{R}_{f,1}=-\mathrm{i}e^{-\mathrm{i}\Omega t} \mathcal{W} \int_{0}^{t}e^{-\mathrm{i}(B_0-\Omega)(t-s)}\eta^{2N+1}(s)\chi_1(B_0-\Omega)B_0^{-1/2}\mathcal{W}^*\bar{\Phi}_{0,2N+1}ds
	\end{align*}
	Take $g=B_0^{-1/2}\mathcal{W}^*\bar{\Phi}_{0,2N+1}$ in \cref{osc-flat} and by $W^{s,p}$ boundedness of the wave operator, we obtain
	\begin{align*}
		\|B^{-1/2}\mathcal{R}_{f,1}\|_{L^{32N}}\leq C|\xi_0|^{2N+1}\langle|\xi_0|^{4N}t \rangle^{-\frac{2N+1}{4N}}+K_1|\xi_0|^{2N+2}\langle|\xi_0|^{4N}t\rangle^{-\frac{2N+1}{4N}}.
	\end{align*} 
	\end{proof}

	Since $\Phi_2$ is the non-singular part, the estimate for $\mathcal{R}_{f,2}$ is simpler.
	\begin{prop}\label{rf2}
		Suppose the bootstrap assumptions \eqref{bt2}, \eqref{bt} are in place. Then
		\begin{align*}
			\|B^{-1/2}\mathcal{R}_{f,2}\|_{L^{32N}}\leq C\bigl(|\xi_0|^{2N+1}\langle t \rangle^{-1+\frac{1}{16N}}+|\xi_0|^{2N+1}\langle|\xi_0|^{4N} t \rangle^{-\frac{2N+1}{4N}}\bigr)  +K_1|\xi_0|^{2N+2}\langle |\xi_0|^{4N}t \rangle^{-\frac{2N+2}{4N}},
		\end{align*}
		where $C$ is an absolute constant and $K_1=K_1(K)$ depends on the constant $K$ in the bootstrap assumption \eqref{bt}.
	\end{prop}
	\begin{proof}
		Integrating by parts, we have
		\begin{align*}
			\mathcal{R}_{f,2}&=\eta^{2N+1}(0)e^{-\mathrm{i}Bt}(B-\Omega-i0)^{-1}\bar{\Phi}_2-\xi^{2N+1}(B-\Omega-\mathrm{i}0)^{-1}\bar{\Phi}_2
		\\ &\quad+e^{-\mathrm{i}\Omega t}\int_{0}^{t}e^{-\mathrm{i} (B-\Omega )(t-s)}\frac{d}{ds}(\eta^{2N+1})(B-\Omega -\mathrm{i}0)^{-1}\bar{\Phi}_{2}ds.
		\end{align*}
		Since
		\begin{align*}
			(B-\Omega-\mathrm{i}0)^{-1}\bar{\Phi}_2 =\mathcal{W}(B_0-\Omega-\mathrm{i}0)^{-1}\bigl(1-\chi_1(B_0-\Omega)\bigr)\mathcal{W}^*\bar{\Phi}_{0,2N+1},
		\end{align*}
		it follows from \cref{wpe} that $(B-\Omega-\mathrm{i}0)^{-1}\bar{\Phi}_2 \in L^p$, for any $p> 1$. 
        Thus, applying \cref{Lp-Lp'} and \cref{con}, we obtain
		\begin{align*}
			\|B^{-1/2}\mathcal{R}_{f,2}\|_{L^{32N}} &\lesssim  |\xi_0|^{2N+1}\langle t \rangle^{-1+\frac{1}{16N}} +|\xi_0|^{2N+1}\langle|\xi_0|^{4N} t \rangle^{-\frac{2N+1}{4N}}
			\\ &\quad+\int_{0}^{t}\langle t-s\rangle^{-1+\frac{1}{16N}}
			\bigl(|\eta(s)|^{2N+3}+|\eta(s)|^{2N}|\mathcal{R}_{\xi}(s)|\bigr)ds
			\\ &\leq C\bigl(|\xi_0|^{2N+1}\langle t \rangle^{-1+\frac{1}{16N}}+|\xi_0|^{2N+1}\langle|\xi_0|^{4N} t \rangle^{-\frac{2N+1}{4N}}\bigr)  +K_1|\xi_0|^{2N+2}\langle |\xi_0|^{4N}t \rangle^{-\frac{2N+2}{4N}}.
		\end{align*}
	\end{proof}

	With the above preparations, we are now ready to prove the improved $L^{32N}$ estimates.

	\begin{prop}\label{32n}
		Suppose the bootstrap assumptions \eqref{bt2}, \eqref{bt} are in place. Then 
		\begin{align*}
			\|B^{-1/2}f\|_{L^{32N}}\leq &C\bigl(|\xi_0|^{2N+1}\langle |\xi_0|^{4N}t \rangle^{-\frac{2N+1}{4N}}+|\xi_0|\langle t\rangle^{-1+\frac{1}{16N}}\bigr)
			\\ &+K_1\bigl(|\xi_0|^{1+\delta}\langle t \rangle^{-\frac{2N+1}{4N}}+|\xi_0|^{2N+\frac{9}{8}}\langle |\xi_0|^{4N}t \rangle^{-\frac{2N+1}{4N}}\bigr)
		\end{align*}
		where $C$ is an absolute constant and $K_1=K_1(K)$ depends on the constant $K$ in the bootstrap assumption \eqref{bt}.
	\end{prop}
	\begin{proof}
		By \eqref{f decom}, we have
		\begin{align*}
		f(t)= e^{-\mathrm{i}B t}f(0)+\mathcal{R}_{f,1}+\mathcal{R}_{f,2}+\hat{\mathcal{R}}_f-\mathrm{i}e^{-\mathrm{i}B t}\sum_{(\mu, \nu) \in M_1}\int_{0}^{t}e^{\mathrm{i} (B-\omega (\nu-\mu))s}\eta^{\nu}\bar{\eta}^{\mu}\bar{\Phi}_{\mu \nu}ds.
		\end{align*}
		Using \cref{Lp-Lp'} and bootstrap assumptions \eqref{bt2}, \eqref{bt}, we obtain
		\begin{align*}
			&\|B^{-1/2}e^{-\mathrm{i}B t}f(0)\|_{L^{32N}}+\sum_{(\mu, \nu) \in M_1}\int_{0}^{t}\left\|e^{-\mathrm{i} B(t-s)}\eta^{\nu}\bar{\eta}^{\mu}B^{-1/2}\bar{\Phi}_{\mu \nu}ds\right\|_{L^{32N}}
			\\ &\leq	C|\xi_0|\langle t\rangle^{-1+\frac{1}{16N}}+K_1\bigl(|\xi_0|^{\frac{5}{4}}\langle t \rangle^{-\frac{2N+1}{4N}}+|\xi_0|^{2N+\frac{3}{2}}\langle |\xi_0|^{4N}t \rangle^{-\frac{2N+1}{4N}}\bigr).
		\end{align*}
		Combining this estimate with \cref{rf}, \cref{rf1}, \cref{rf2}, we complete the proof.
	\end{proof}
	
	\begin{proof}[Proof of \cref{conm}]
		Condition \eqref{cond} implies
		\begin{equation}\label{ini}
		\begin{aligned}
			&\|B^{-1/2}f(0)\|_{L^{32N}}\leq C|\xi_0|,
			\\ &\| \langle x\rangle ^{-\sigma}B^{1/2}f(0)\|_{L^{4}}\leq C |\xi_0|,
			\\ &|\mathcal{R}_{\xi}(0)|\leq C |\xi_0|^2.
		\end{aligned}
	\end{equation}
		We pick a large enough absolute constant $K$ such that $K\geq 100C$, where $C$ is the absolute constant appears in \eqref{ini} and \cref{rxie,l4,32n}.
		Then, by \cref{rxie,l4,32n}, for sufficiently small $|\xi_0|$, we obtain the improved bound.
		
	\end{proof}
	\section{Proof of \cref{thm}}\label{last}
	\begin{proof}[Proof of \cref{thm}]
		By \cref{bt1,conm}, we obtain \cref{thm2}. Denote the original variables to be $(\xi',f')=\mathcal{T}_{2N}(\xi,f)$.  By \eqref{cond1}, the initial
		 data $(\xi'_0,f'_0)$ satisfies
		 \begin{align*}
			\|B^{-1/2}f'_0\|_{X}\lesssim|\xi'_0|.
		 \end{align*}
		 It follows from \cref{nft} (ii) that
		 \begin{align*}
			\|B^{-1/2}f_0\|_{X}\lesssim|\xi_0|\approx|\xi'_0|.
		 \end{align*}
		 Thus, applying \cref{thm2} and the properties of the normal form transformation, we obtain
		 \begin{align*}
			|\xi'(t)|\approx\frac{|\xi'_0|}{(1+|\xi'_0|^{4N}t)^{\frac{1}{4N}}}
		 \end{align*}
		 and
		 \begin{align*}
			\|B^{-1/2}f'\|_{L^{32N}}\lesssim|\xi'_0|\langle t \rangle^{-\frac{3}{4N}}+|\xi'_0|^{3}\langle |\xi'_0|^{4N}t\rangle^{-\frac{2N+1}{4N}}\lesssim\langle t\rangle^{-\frac{3}{4N}}.
		 \end{align*}
		This completes the proof of \cref{thm}.
	\end{proof}
	\section*{Acknowledgements}
	The author would like to thank Prof. Zhen Lei and Dr. Zhaojie Yang for many helpful discussions.

\section*{Disclosure of AI assistance}
ChatGPT 6.0 Astra was used to improving writing. The author takes full responsibility for the contents of this article.

	\appendix
	\section{Technical lemmas}
	We first prove the following convolution inequalities which are frequently used in estimating the continuous mode.
	\begin{lem}\label{con}
		Let $0\leq\beta,\sigma<1$ with $\beta+\sigma<1$. For any $0<\alpha<1$, it holds that
		\begin{align*}
			\int_{0}^{t} \langle t-s\rangle^{-1+\alpha}\langle |\xi_0|^{4N}s\rangle^{-\beta}\langle s\rangle^{-\sigma}ds \lesssim \langle |\xi_0|^{4N}t\rangle^{-\beta}\langle t\rangle^{\alpha-\sigma}.
		\end{align*}
		For $\alpha=0$, we have
		\begin{align*}
			\int_{0}^{t} \langle t-s\rangle^{-1}\langle |\xi_0|^{4N}s\rangle^{-\beta}\langle s\rangle^{-\sigma}ds \lesssim\langle |\xi_0|^{4N}t\rangle^{-\beta}\langle t\rangle^{-\sigma}\log(2+t).
		\end{align*}
    \end{lem}
	\begin{proof}
		 For any $0\leq s\leq t$, we have
		\begin{align*}
			\frac{\langle |\xi_0|^{4N}t\rangle}{\langle |\xi_0|^{4N}s\rangle} \leq\frac{\langle t\rangle}{\langle s\rangle}.
		\end{align*}
		Thus,
		\begin{align*}
			\int_{0}^{t} \langle t-s\rangle^{-1+\alpha}\langle |\xi_0|^{4N}s\rangle^{-\beta}\langle s\rangle^{-\sigma}ds &\lesssim \langle |\xi_0|^{4N}t\rangle^{-\beta}\langle t\rangle^{\beta}\int_{0}^{t} \langle t-s\rangle^{-1+\alpha}\langle s\rangle^{-\beta-\sigma}ds
			\\ &\lesssim
			\begin{cases}
				\langle |\xi_0|^{4N}t\rangle^{-\beta}\langle t\rangle^{\alpha-\sigma},&0<\alpha<1,\\
           \langle |\xi_0|^{4N}t\rangle^{-\beta}\langle t\rangle^{-\sigma} \log(2+t),&\alpha=0,
			\end{cases}.
		\end{align*}
	\end{proof}
	
	The proof of \cref{osc-flat} relies on the following asymptotic expansion for the free Klein--Gordon evolution, which follows from the stationary phase method; see \cite{hom}.
	\begin{lem}\label{kg-asy}
		Let
		\begin{align*}
			K(s,x)&=e^{-\mathrm{i}B_0s}\chi_1(B_0-\Omega)g\\ &=\int_{\bR^2}e^{\mathrm{i}x\cdot k-\mathrm{i}s\sqrt{|k|^2+m^2}}\chi_1(\sqrt{|k|^2+m^2} -\Omega)\hat{g}(k)dk.
		\end{align*}
		There exist constants $1<a_1<a_2<\infty$ and $0<\epsilon\ll 1$ such that the following statements hold:
		\begin{enumerate}
			\item If $\frac{s}{|x|}\in(a_1,a_2)$, then
			\begin{align*}
				K(s,x)=-\frac{2\pi  \mathrm{i}ms}{s^2-|x|^2}e^{-\mathrm{i}m\sqrt{s^2-|x|^2}}\chi_1(\frac{ms}{\sqrt{s^2-|x|^2}}-\Omega)\hat{g}(\frac{mx}{\sqrt{s^2-|x|^2}})+O((1+s+|x|)^{-2}).
			\end{align*}
			\item For any $M \geq 1$, if $\frac{s}{|x|}\notin(a_1+\epsilon,a_2-\epsilon)$, then
			\begin{align*}
				|K(s,x)|\lesssim_M(1+s+|x|)^{-M},
			\end{align*}
		\end{enumerate}
	\end{lem}

	\bibliographystyle{plain}
	\bibliography{ref}

@article {K,
    AUTHOR = {Yajima, Kenji},
     TITLE = {{$L^p$}-boundedness of wave operators for two-dimensional
              {S}chr\"odinger operators},
   JOURNAL = {Comm. Math. Phys.},
  FJOURNAL = {Communications in Mathematical Physics},
    VOLUME = {208},
      YEAR = {1999},
    NUMBER = {1},
     PAGES = {125--152},
      ISSN = {0010-3616,1432-0916},
   MRCLASS = {35P25 (35J10 47A40 47F05 47N50 81U05)},
  MRNUMBER = {1729881},
MRREVIEWER = {Ricardo\ Weder},
       DOI = {10.1007/s002200050751},
       URL = {https://doi.org/10.1007/s002200050751},
}

@article {lly1,
    AUTHOR = {Lei, Zhen and Liu, Jie and Yang, Zhaojie},
     TITLE = {Energy transfer, weak resonance, and {F}ermi's golden rule in
              {H}amiltonian nonlinear {K}lein-{G}ordon equations},
   JOURNAL = {Comm. Partial Differential Equations},
  FJOURNAL = {Communications in Partial Differential Equations},
    VOLUME = {51},
      YEAR = {2026},
    NUMBER = {5},
     PAGES = {585--618},
      ISSN = {0360-5302,1532-4133},
   MRCLASS = {35L10 (35B40)},
  MRNUMBER = {5113141},
       DOI = {10.1080/03605302.2026.2703230},
       URL = {https://doi.org/10.1080/03605302.2026.2703230},
}

@article {bc,
    AUTHOR = {Bambusi, Dario and Cuccagna, Scipio},
     TITLE = {On dispersion of small energy solutions to the nonlinear
              {K}lein {G}ordon equation with a potential},
   JOURNAL = {Amer. J. Math.},
  FJOURNAL = {American Journal of Mathematics},
    VOLUME = {133},
      YEAR = {2011},
    NUMBER = {5},
     PAGES = {1421--1468},
      ISSN = {0002-9327,1080-6377},
   MRCLASS = {35L71 (35B40 35J10 35Q40)},
  MRNUMBER = {2843104},
MRREVIEWER = {Philip\ Jameson\ Graber},
       DOI = {10.1353/ajm.2011.0034},
       URL = {https://doi.org/10.1353/ajm.2011.0034},
}

@article {wed,
    AUTHOR = {Weder, Ricardo},
     TITLE = {The {$W_{k,p}$}-continuity of the {S}chr\"odinger wave
              operators on the line},
   JOURNAL = {Comm. Math. Phys.},
  FJOURNAL = {Communications in Mathematical Physics},
    VOLUME = {208},
      YEAR = {1999},
    NUMBER = {2},
     PAGES = {507--520},
      ISSN = {0010-3616,1432-0916},
   MRCLASS = {34L25 (35P25 47A40 47E05 81U05)},
  MRNUMBER = {1729096},
MRREVIEWER = {Lech\ Zielinski},
       DOI = {10.1007/s002200050767},
       URL = {https://doi.org/10.1007/s002200050767},
}

@article {agm,
    AUTHOR = {Agmon, Shmuel},
     TITLE = {Spectral properties of {S}chr\"odinger operators and
              scattering theory},
   JOURNAL = {Ann. Scuola Norm. Sup. Pisa Cl. Sci. (4)},
  FJOURNAL = {Annali della Scuola Normale Superiore di Pisa. Classe di
              Scienze. Serie IV},
    VOLUME = {2},
      YEAR = {1975},
    NUMBER = {2},
     PAGES = {151--218},
      ISSN = {0391-173X,2036-2145},
   MRCLASS = {35P25 (47F05)},
  MRNUMBER = {397194},
MRREVIEWER = {S.\ T.\ Kuroda},
       URL = {http://www.numdam.org/item?id=ASNSP_1975_4_2_2_151_0},
}

@article {kk,
    AUTHOR = {Kopylova, E. A. and Komech, A. I.},
     TITLE = {Long time decay for 2{D} {K}lein-{G}ordon equation},
   JOURNAL = {J. Funct. Anal.},
  FJOURNAL = {Journal of Functional Analysis},
    VOLUME = {259},
      YEAR = {2010},
    NUMBER = {2},
     PAGES = {477--502},
      ISSN = {0022-1236,1096-0783},
   MRCLASS = {35Q40 (35B40 47F05 47N50)},
  MRNUMBER = {2644110},
MRREVIEWER = {Atanas\ G.\ Stefanov},
       DOI = {10.1016/j.jfa.2010.03.026},
       URL = {https://doi.org/10.1016/j.jfa.2010.03.026},
}

@article {sw,
    AUTHOR = {Soffer, A. and Weinstein, M. I.},
     TITLE = {Resonances, radiation damping and instability in {H}amiltonian
              nonlinear wave equations},
   JOURNAL = {Invent. Math.},
  FJOURNAL = {Inventiones Mathematicae},
    VOLUME = {136},
      YEAR = {1999},
    NUMBER = {1},
     PAGES = {9--74},
      ISSN = {0020-9910,1432-1297},
   MRCLASS = {37K55 (35L70 35Q40 37J40 81V80)},
  MRNUMBER = {1681113},
MRREVIEWER = {C.\ Eugene\ Wayne},
       DOI = {10.1007/s002220050303},
       URL = {https://doi.org/10.1007/s002220050303},
}

@article {lp,
    AUTHOR = {L\'eger, Tristan and Pusateri, Fabio},
     TITLE = {Internal modes and radiation damping for quadratic
              {K}lein-{G}ordon in 3{D}},
   JOURNAL = {Mem. Amer. Math. Soc.},
  FJOURNAL = {Memoirs of the American Mathematical Society},
    VOLUME = {318},
      YEAR = {2026},
    NUMBER = {1615},
     PAGES = {v+145},
      ISSN = {0065-9266,1947-6221},
      ISBN = {978-1-4704-7841-4; 978-1-4704-8610-5},
   MRCLASS = {35L15 (35B40)},
  MRNUMBER = {5042655},
       DOI = {10.1090/memo/1615},
       URL = {https://doi.org/10.1090/memo/1615},
}

@misc{chen,
      title={Global dynamics for the 1d quartic Klein-Gordon equation with an internal mode}, 
      author={Gong Chen and Gael Y. Diebou and Adilbek Kairzhan and Fabio Pusateri},
      year={2026},
      eprint={2610.06456},
      archivePrefix={arXiv},
      primaryClass={math.AP},
      url={https://arxiv.org/abs/2610.06456}, 
}

@book {ct,
    AUTHOR = {Cazenave, Thierry and Haraux, Alain},
     TITLE = {An introduction to semilinear evolution equations},
    SERIES = {Oxford Lecture Series in Mathematics and its Applications},
    VOLUME = {13},
      NOTE = {Translated from the 1990 French original by Yvan Martel and
              revised by the authors},
 PUBLISHER = {The Clarendon Press, Oxford University Press, New York},
      YEAR = {1998},
     PAGES = {xiv+186},
      ISBN = {0-19-850277-X},
   MRCLASS = {35-02 (34G20 35-01 47H20 47N20)},
  MRNUMBER = {1691574},
MRREVIEWER = {Sergiu\ Aizicovici},
}

@book {hom,
    AUTHOR = {H\"ormander, Lars},
     TITLE = {Lectures on nonlinear hyperbolic differential equations},
    SERIES = {Math\'ematiques \& Applications (Berlin) [Mathematics \&
              Applications]},
    VOLUME = {26},
 PUBLISHER = {Springer-Verlag, Berlin},
      YEAR = {1997},
     PAGES = {viii+289},
      ISBN = {3-540-62921-1},
   MRCLASS = {35Lxx (35A27 35B65 35D05 35Sxx)},
  MRNUMBER = {1466700},
MRREVIEWER = {Jean-Marc\ Delort},
}

@article{lly2,
  author  = {Lei, Zhen and Liu, Jie and Yang, Zhaojie},
  title   = {Resonances, Energy Transfer and Radiation
             in {H}amiltonian Nonlinear Wave Equations
             with Multiple Internal Modes},
  journal = {Annales Henri Poincar{\'e}},
  year    = {2026},
  doi     = {10.1007/s00023-026-01729-5},
  url     = {https://doi.org/10.1007/s00023-026-01729-5}
}

@article {ty,
    AUTHOR = {Tsai, Tai-Peng and Yau, Horng-Tzer},
     TITLE = {Asymptotic dynamics of nonlinear {S}chr\"odinger equations:
              resonance-dominated and dispersion-dominated solutions},
   JOURNAL = {Comm. Pure Appl. Math.},
  FJOURNAL = {Communications on Pure and Applied Mathematics},
    VOLUME = {55},
      YEAR = {2002},
    NUMBER = {2},
     PAGES = {153--216},
      ISSN = {0010-3640,1097-0312},
   MRCLASS = {35Q55 (35P25)},
  MRNUMBER = {1865414},
MRREVIEWER = {Woodford\ W.\ Zachary},
       DOI = {10.1002/cpa.3012},
       URL = {https://doi.org/10.1002/cpa.3012},
}

@article {sigal,
    AUTHOR = {Sigal, I. M.},
     TITLE = {Nonlinear wave and {S}chr\"odinger equations. {I}.
              {I}nstability of periodic and quasiperiodic solutions},
   JOURNAL = {Comm. Math. Phys.},
  FJOURNAL = {Communications in Mathematical Physics},
    VOLUME = {153},
      YEAR = {1993},
    NUMBER = {2},
     PAGES = {297--320},
      ISSN = {0010-3616,1432-0916},
   MRCLASS = {35B10 (35B15 35L70 35Q55 47N50 81Q05)},
  MRNUMBER = {1218303},
       URL = {http://projecteuclid.org/euclid.cmp/1104252682},
}

@article {as,
    AUTHOR = {An, Xinliang and Soffer, Avy},
     TITLE = {Fermi's golden rule and {$H^1$} scattering for nonlinear
              {K}lein-{G}ordon equations with metastable states},
   JOURNAL = {Discrete Contin. Dyn. Syst.},
  FJOURNAL = {Discrete and Continuous Dynamical Systems},
    VOLUME = {40},
      YEAR = {2020},
    NUMBER = {1},
     PAGES = {331--373},
      ISSN = {1078-0947,1553-5231},
   MRCLASS = {35L71 (35B34 35B40 35L15 35P25)},
  MRNUMBER = {4026962},
       DOI = {10.3934/dcds.2020013},
       URL = {https://doi.org/10.3934/dcds.2020013},
}

@article {lp1,
    AUTHOR = {L\'eger, Tristan and Pusateri, Fabio},
     TITLE = {Internal mode-induced growth in 3d nonlinear {K}lein-{G}ordon
              equations},
   JOURNAL = {Atti Accad. Naz. Lincei Rend. Lincei Mat. Appl.},
  FJOURNAL = {Atti della Accademia Nazionale dei Lincei. Rendiconti Lincei.
              Matematica e Applicazioni},
    VOLUME = {33},
      YEAR = {2022},
    NUMBER = {3},
     PAGES = {695--727},
      ISSN = {1120-6330,1720-0768},
   MRCLASS = {35P25 (35L70 35Q49 37K55)},
  MRNUMBER = {4536425},
       DOI = {10.4171/rlm/986},
       URL = {https://doi.org/10.4171/rlm/986},
}

@article {kmm,
    AUTHOR = {Kowalczyk, Micha\l{} and Martel, Yvan and Mu\~noz, Claudio},
     TITLE = {Kink dynamics in the {$\phi^4$} model: asymptotic stability
              for odd perturbations in the energy space},
   JOURNAL = {J. Amer. Math. Soc.},
  FJOURNAL = {Journal of the American Mathematical Society},
    VOLUME = {30},
      YEAR = {2017},
    NUMBER = {3},
     PAGES = {769--798},
      ISSN = {0894-0347,1088-6834},
   MRCLASS = {35L71 (35B35 35Q51 37K40)},
  MRNUMBER = {3630087},
MRREVIEWER = {Marta\ Lewicka},
       DOI = {10.1090/jams/870},
       URL = {https://doi.org/10.1090/jams/870},
}

@book {dm,
    AUTHOR = {Delort, Jean-Marc and Masmoudi, Nader},
     TITLE = {Long-time dispersive estimates for perturbations of a kink
              solution of one-dimensional cubic wave equations},
    SERIES = {Memoirs of the European Mathematical Society},
    VOLUME = {1},
 PUBLISHER = {EMS Press, Berlin},
      YEAR = {2022},
     PAGES = {ix+280},
      ISBN = {978-3-98547-020-4; 978-3-98547-520-9},
   MRCLASS = {35-02 (35B35 35B40 35L71 35P25 35S50)},
  MRNUMBER = {4529848},
       DOI = {10.4171/mems/1},
       URL = {https://doi.org/10.4171/mems/1},
}

@article{lppss1,
  author  = {L{\"u}hrmann, Jonas and Palacios, Jos{\'e} M.
             and Pusateri, Fabio and Schlag, Wilhelm
             and Shahshahani, Sohrab},
  title   = {Asymptotic stability of the degree-one vortex
             in the abelian {Yang--Mills--Higgs} model:
             Spectral Theory and Numerics},
  journal = {arXiv preprint arXiv:2608.10608},
  year    = {2026}
}

@article{lppss2,
  author  = {L{\"u}hrmann, Jonas and Palacios, Jos{\'e} M.
             and Pusateri, Fabio and Schlag, Wilhelm
             and Shahshahani, Sohrab},
  title   = {Asymptotic stability of the degree-one vortex
             in the abelian {Yang--Mills--Higgs} model:
             Linear Theory},
  journal = {arXiv preprint arXiv:2608.10609},
  year    = {2026}
}

@article{lppss3,
  author  = {L{\"u}hrmann, Jonas and Palacios, Jos{\'e} M.
             and Pusateri, Fabio and Schlag, Wilhelm
             and Shahshahani, Sohrab},
  title   = {Asymptotic stability of the degree-one vortex
             in the abelian {Yang--Mills--Higgs} model},
  journal = {arXiv preprint arXiv:2608.10610},
  year    = {2026}
}

@article {rs,
    AUTHOR = {Rodnianski, Igor and Schlag, Wilhelm},
     TITLE = {Time decay for solutions of {S}chr\"odinger equations with
              rough and time-dependent potentials},
   JOURNAL = {Invent. Math.},
  FJOURNAL = {Inventiones Mathematicae},
    VOLUME = {155},
      YEAR = {2004},
    NUMBER = {3},
     PAGES = {451--513},
      ISSN = {0020-9910,1432-1297},
   MRCLASS = {35Q40 (35B40 35B45 35B65 47A40 81Q05)},
  MRNUMBER = {2038194},
MRREVIEWER = {Tuncay\ Aktosun},
       DOI = {10.1007/s00222-003-0325-4},
       URL = {https://doi.org/10.1007/s00222-003-0325-4},
}

@article {jss,
    AUTHOR = {Journ\'e, J.-L. and Soffer, A. and Sogge, C. D.},
     TITLE = {Decay estimates for {S}chr\"odinger operators},
   JOURNAL = {Comm. Pure Appl. Math.},
  FJOURNAL = {Communications on Pure and Applied Mathematics},
    VOLUME = {44},
      YEAR = {1991},
    NUMBER = {5},
     PAGES = {573--604},
      ISSN = {0010-3640,1097-0312},
   MRCLASS = {35J10 (35B45 35P05)},
  MRNUMBER = {1105875},
MRREVIEWER = {P.\ Szeptycki},
       DOI = {10.1002/cpa.3160440504},
       URL = {https://doi.org/10.1002/cpa.3160440504},
}
\end{document}